\documentclass[reqno,11pt]{amsart}
\usepackage[letterpaper,hmargin=1.25in,vmargin=0.9in]{geometry}
\usepackage[T1]{fontenc}
\usepackage{lmodern}
\usepackage{microtype}
\usepackage{mathtools,amssymb,mathrsfs}
\usepackage[unicode,hidelinks]{hyperref}
\allowdisplaybreaks[1]
\newcommand{\R}{\mathbb{R}}
\newcommand{\Z}{\mathbb{Z}}

\newcommand{\eps}{\varepsilon}
\DeclareMathOperator{\conv}{conv}
\DeclareMathOperator{\interior}{int}
\DeclareMathOperator{\vol}{vol}
\newcommand{\doi}[1]{DOI: \href{https://doi.org/#1}{\nolinkurl{#1}}}

\theoremstyle{plain}
\newtheorem{theorem}{Theorem}[section]
\newtheorem{proposition}[theorem]{Proposition}
\newtheorem{lemma}[theorem]{Lemma}
\newtheorem{corollary}[theorem]{Corollary}
\newtheorem{conjecture}{Conjecture}[section]
\theoremstyle{definition}
\newtheorem{remark}{Remark}[section]
\numberwithin{equation}{section}

\newcommand{\C}{\mathbb C}
\newcommand{\Q}{\mathbb Q}
\newcommand{\FF}{\mathcal F}
\newcommand{\BB}{\mathcal B}
\newcommand{\GG}{\mathcal G}
\newcommand{\ww}{\mathrm w}
\newcommand{\arx}[1]{\href{https://arxiv.org/abs/#1}{arXiv:#1}}

\DeclareMathOperator{\Span}{span}
\title[The flatness and subspace flatness conjectures]{The flatness and subspace flatness conjectures}
\author{Jun Wang}
\address{School of Mathematical Sciences \& Institute of Mathematics and Interdisciplinary Sciences, Tianjin Normal University, Tianjin 300387, China}
\email{junwang@tjnu.edu.cn}

\author{Fei Xue}
\address{School of Mathematical Sciences, Nanjing Normal University, Nanjing 210046, China}
\email{05429@njnu.edu.cn}
\date{}
\hypersetup{pdftitle={The flatness and subspace flatness conjectures},pdfauthor={Jun Wang and Fei Xue},pdfsubject={Geometry of numbers},pdfkeywords={Flatness conjecture, Kannan-Lovasz subspace flatness conjecture, covering minima, lattice width, lattice projections}}
\begin{document}
\begin{abstract}
We prove the flatness conjecture and the Kannan--Lov\'asz subspace flatness conjecture. Let $K$ be a convex body in $\R^n$ whose interior contains no point of a full-rank lattice $\Lambda$. We show that its lattice width is at most $2n/(n+1)^{1/n}$. For centrally symmetric bodies the sharp bound is $n$. Moreover, there is an orthogonal projection $\pi_d$ onto a $d$-dimensional subspace, $d\ge1$, for which $\pi_d\Lambda$ is a lattice and
$$\left(\frac{\vol_d(\pi_d K)}{\det(\pi_d\Lambda)}\right)^{1/d}\le \sum_{j=1}^n(j!)^{-1/j}+\frac{1-(n!)^{-1/n}}2=e\log n+O(1).$$
Together with the simplices of Mayrhofer, Schade and Weltge, the width bound gives $\lim_{n\to\infty}\operatorname{Flt}(n)/n=2$. The projected volume bound has optimal order. Both bounds follow from a covering radius estimate in terms of projected volumes. We relate the dimension of a space of restricted monomials to projections of sums of lattice points in a dilate of $K$. We then compare weighted volumes on a ball and a surrounding annulus to bound the size of a hollow translate.
\end{abstract}
\maketitle

\section{Introduction}\label{intro}

Let $K$ be a convex body in $\R^n$, i.e. a compact convex body with nonempty interior. For a measurable subset $M\subset\R^n$, we denote by $\vol_n(M)$ its volume, that is, its Lebesgue measure. A lattice is a discrete additive subgroup of $\R^n$. Every full-rank lattice $\Lambda\subset \R^n$ can be written as $A\Z^n$ for some invertible matrix $A\in GL_{n}(\R)$, and its determinant $\det(\Lambda)=\lvert \det(A)\rvert$. The dual lattice of $\Lambda$ is $\Lambda^*=\{\mathbf{x}\in\R^n:\langle \mathbf{x},\mathbf{y}\rangle\in \Z,\mathbf{y}\in \Lambda\}$.

\subsection{The flatness constant conjecture}
For an arbitrary convex body $K$, if its interior $\interior K$ contains no lattice points of $\Lambda$, then we call $K$ a hollow body. One important property of hollow bodies in fixed dimension is that they are ``flat'', which means that there exists a lattice hyperplane such that the number of lattice hyperplanes which parallel to it that intersect the body is bounded by a number depending only on the dimension. We refer to this result as the flatness theorem. The number of lattice hyperplanes can be measured by the lattice width of $K$ with respect to $\Lambda$,
$$\ww(K,\Lambda)=\min_{\mathbf{o}\ne \mathbf{u}\in\Lambda^*}
 \max_{\mathbf{x},\mathbf{y} \in K}\langle \mathbf{u},\mathbf{x}-\mathbf{y}\rangle.$$ The flatness constant is
$$\operatorname{Flt}(n)=\sup_{\interior K\cap\Lambda=\varnothing}\ww(K,\Lambda).$$ The flatness theorem goes back to Khinchin's work on Diophantine approximation \cite{Khi}. It asserts that $\operatorname{Flt}(n)$ is finite. If $\mathbf{u}$ attains the width, at most $\lfloor\ww(K,\Lambda)\rfloor+1$ of the lattice hyperplanes $\langle \mathbf{u},\mathbf{x}\rangle=k$ intersect $K$, where $k\in\Z$. Restricting the search for lattice points to these hyperplanes is one of the ideas underlying Lenstra's algorithm for integer programming in fixed dimension \cite{Len}. The simplex $n\conv(\mathbf{0},\mathbf{e}_1,\ldots,\mathbf{e}_n)$, where the $\mathbf{e}_j$ are the standard unit vectors, is a hollow body of lattice width $n$, which implies $\operatorname{Flt}(n)\ge n.$ In 2022, Mayrhofer, Schade and Weltge \cite{MSW} constructed simplices giving
$$\operatorname{Flt}(n)\ge 2n-O(\sqrt n).$$
The flatness conjecture asks for a linear upper bound for arbitrary convex bodies.

\begin{conjecture}[Flatness constant conjecture, see~\cite{BLPS,Bar}]\label{conj1}
For $n\ge1$, $$\operatorname{Flt}(n)=O(n),$$
with absolute implied constants.
\end{conjecture}
In 1987, Kannan and Lov\'asz \cite{KL} proved the upper bound $O(n^2)$. In 1999,  Banaszczyk, Litvak, Pajor and Szarek \cite{BLPS} obtained $O(n^{3/2})$ by bounding the width in terms of the mean widths of a suitable affine image of the body and its polar. As they observed, Rudelson's estimate \cite{Rud} for the product gives $O(n^{4/3}\log^{O(1)}(2n))$. In 2023, Reis and Rothvoss \cite{RR} obtained $O(n\log^3(2n))$. They improved this to $O(n\log^2(2n))$ (Theorem~68) in 2026. Later that year Bizeul \cite{Biz} obtained $O(n\log(2n))$ by sharpening the mean width estimates. See also the independent work of Paouris and Pathak \cite{PPa} on mean width. Recently, Letwin, Reis and Rothvoss \cite[Corollary~1.4]{LRR} obtained that
\begin{equation}\label{best known flatness constant}
\operatorname{Flt}(n)=O(n\sqrt{\log(2n)}).
\end{equation}

\subsection{The subspace flatness conjecture}
Kannan and Lov\'asz \cite{KL} extended the problem from projections onto lines to projections of arbitrary dimension. For $1\le d\le n$, let $\pi_d$ range over the orthogonal projections onto $d$-dimensional subspaces for which $\pi_d\Lambda$ is a lattice. Equivalently, $\ker\pi_d$ is a lattice subspace, that is, a subspace spanned by vectors of $\Lambda$. 
The subspace flatness constant is
$$C_{\mathrm{KL}}(n)=\sup_{\interior K\cap\Lambda=\varnothing}
 \min_{1\le d\le n}\min_{\pi_d}
 \left(\frac{\vol_d(\pi_d K)}{\det(\pi_d\Lambda)}\right)^{1/d}.$$

In 1988, Kannan and Lov\'asz \cite{KL} proved that $C_{\mathrm{KL}}(n)\le n$. In their preliminary report \cite[1987 report, pp.~23--25]{KL}, they asked how far this bound could be reduced. Their simplex $S_n=\conv(\mathbf 0,\mathbf e_1,2\mathbf e_2,\ldots,n\mathbf e_n)$ gives $C_{\mathrm{KL}}(n)\ge H_n=\sum_{j=1}^n1/j$ (see Section~\ref{sharp}). Dadush \cite[Conjecture~7.4.5]{Dad} formulated the following conjecture in 2012.

\begin{conjecture}[Subspace flatness conjecture]\label{klconj}
For $n\ge1$,
$$C_{\mathrm{KL}}(n)=O(\log(2n)),$$
with an absolute implied constant.
\end{conjecture}

For ellipsoids, Dadush and Regev \cite{DR} related the problem to a reverse Minkowski theorem. Regev and Stephens-Davidowitz \cite{RSD} proved such a theorem and deduced the sharp order $\sqrt{\log(2n)}$ assuming the slicing conjecture, since proved by Klartag and Lehec \cite{KLe}. See \cite[Theorem~73]{RR}.

For general convex bodies, Reis and Rothvoss \cite[Theorem~2]{RR} obtained $O(\log^3(2n))$ in 2023. See also the survey \cite{Roth}. Letwin, Reis and Rothvoss \cite[Corollary~1.3]{LRR} proved that
\begin{equation}\label{oldkl}
 C_{\mathrm{KL}}(n)=O(\log^{3/2}(2n)).
\end{equation}

\subsection{Our contributions}
We determine the orders predicted by Conjectures~\ref{conj1} and~\ref{klconj}, and the leading constant for lattice width.

\begin{theorem}\label{two}
For $n\ge1$,
$$\operatorname{Flt}(n)\le\frac{2n}{(n+1)^{1/n}},\qquad
 H_n\le C_{\mathrm{KL}}(n)\le C_n=e\log n+O(1),$$
where $C_n=\sum_{d=1}^n(d!)^{-1/d}+\frac12(1-(n!)^{-1/n})$. In particular, $\lim_{n\to\infty}\operatorname{Flt}(n)/n=2$. Among centrally symmetric hollow convex bodies the maximum lattice width is $n$.
\end{theorem}

Both bounds follow from an estimate for the covering radius
$$\mu(K,\Lambda)=\min\{t\ge0:tK+\Lambda=\R^n\}.$$
For each dimension $d$ put
$$R(\pi_d)=\left(\frac{\det(\pi_d\Lambda)}{\vol_d(\pi_d K)}\right)^{1/d},
 \qquad R_d=R_d(K,\Lambda)=\max_{\pi_d}R(\pi_d).$$
The extrema over projections are attained, as we show in Section~\ref{consequences}.
A lattice covering has density at least one. Projecting a covering gives $R(\pi_d)\le\mu(\pi_d K,\pi_d\Lambda)\le\mu(K,\Lambda)$. Kannan and Lov\'asz \cite{KL,RR} proved that
\begin{equation}\label{KLdef}
 \mu_{\mathrm{KL}}(K,\Lambda)\le \mu(K,\Lambda)\le n\mu_{\mathrm{KL}}(K,\Lambda),
 \qquad \mu_{\mathrm{KL}}(K,\Lambda)=\max_{1\le d\le n}R_d.
\end{equation}
We bound $\mu$ in terms of the individual $R_d$.

\begin{theorem}\label{main}
For every convex body $K$ and full-rank lattice $\Lambda$ in $\R^n$,
\begin{equation}\label{radius}
 \mu(K,\Lambda)\le
 \max_{1\le k\le n}\frac{R_k}{(k!)^{1/k}}
 +\sum_{d=1}^n\max_{d\le k\le n}\frac{R_k}{(k!)^{1/k}}.
\end{equation}
\end{theorem}

Makai's inequality \cite[Corollary~4.1]{LX} gives $R_k/(k!)^{1/k}\le 2R_1/(k+1)^{1/k}$. Also $R_k\le\mu_{\mathrm{KL}}$. Since $(k+1)^{1/k}$ decreases and $(k!)^{1/k}$ increases, \eqref{radius} yields
$$\mu\le\frac{2(n+1)}{(n+1)^{1/n}}R_1,\qquad
  \mu\le\left(1+\sum_{d=1}^n(d!)^{-1/d}\right)\mu_{\mathrm{KL}}.$$
Both conjectures follow since $R_1=1/\ww(K,\Lambda)$, $\mu\ge1$ for hollow $K$ and $(d!)^{1/d}\sim d/e$. To sharpen these bounds we use the additivity of the covering radius under direct sums proved by Codenotti, Santos and Schymura \cite[Corollary~2.2]{CSS}.

\subsection*{Proof idea}

In lattice coordinates take $\mathbf 0\in\interior K$ and choose $c>0$ with $[-1,1]^n\subset cK$. For $M\ge c$ let $A_j$ consist of all sums of $j$ lattice points in $(M+c)K$, allowing repetitions. Let $V_j$ be the span of the monomials $z^{\mathbf m}$ with $\mathbf m\in A_j$. Then products of $j$ elements of $V_1$ span $V_j$. We adapt the variational method of the OpenAI preprint on Fujita's conjecture \cite[Sections~5 and~6]{OAI}. For a family of maps $F_h$ tending to $F_0$, the orders in $h$ of $f\circ F_h$ give a filtration of $V_j$. We call the image of $F_0$ the center of the family. We minimize the sum of the order of the Jacobian and a function of the orders in finitely many degrees.

Fix a sufficiently large integer $B$. For every center $W$ of dimension $d>0$ we find a projection $\pi_d$ such that
$$\dim(V_B|_W)\ge\#\pi_d A_B.$$
Each point of $MK$ lies in a unit cube with vertices in $A_1$. By counting sums in the projected lattice we obtain a lower bound for $\#\pi_d A_B$ in terms of the least $d$-dimensional projected volume of $MK$ measured in lattice units. Multiplication by elements of $V_B$ then gives a growth estimate in higher degrees. We add one degree at a time to exclude centers of successively smaller dimensions. The minimizer may change at each step. By controlling the filtration in the same space $V_B$ we retain the contributions of the preceding degrees. Their sum gives the bound in \eqref{radius}.

When the center is a point, we divide each basis element by the power of $h$ given by its order. Their squared moduli give a weight for which a surrounding annulus has negligible mass compared with the inner ball. If the covering radius were too large, a hollow translate at this radius would give a reverse bound by integration by parts. The contradiction proves \eqref{radius}.

\subsection*{Acknowledgments}

We thank Victor Reis and Thomas Rothvoss for their helpful correspondence. With the aid of GPT-6.2 Astra, both groups had independently arrived at a possible proof of the subspace flatness conjecture using algebraic geometry. We wished to find a proof relying solely on convex geometry and the geometry of numbers.

Following the appearance of the proof by Song and Zhang \cite{SZ}, we decided to make public the present version of our work based on lattice point sumsets and filtrations.

GPT-6.3 Astra played a substantial role in improving the proofs and preparing the manuscript. The authors retain full responsibility for all mathematical claims and conclusions.

\section{Sums and projections of lattice points}\label{sumsets}

For a list $r=(r_1,\ldots,r_n)$ of positive numbers put
\begin{equation}\label{envelope}
 g_d(r)=\max_{d\le k\le n}\frac{r_k}{(k!)^{1/k}},\qquad
 L_n(r)=g_1(r)+\sum_{d=1}^n g_d(r).
\end{equation}
Writing $R(K,\Lambda)=(R_1,\ldots,R_n)$, we have to prove $\mu(K,\Lambda)\le L_n(R(K,\Lambda))$.

We may take $\Lambda=\Z^n$. Indeed, a linear surjection $T$ of rank $d$ whose kernel is a lattice subspace factors as $T=S\pi_d$, where $\pi_d$ projects onto $(\ker T)^\perp$ and $S$ is the restriction of $T$ to that subspace. The isomorphism $S$ multiplies projected volume and lattice determinant by the same factor. Thus $R_d$, like $\mu$, is unchanged by applying an invertible linear map to both $K$ and $\Lambda$.

We record how to choose a hollow translate. After translating $K$ so that $\mathbf 0\in\interior K$, put
$$p_K(x)=\min\{s\ge0:x\in sK\},\qquad
 d_{K,\Lambda}(x)=\min_{\lambda\in\Lambda}p_K(x-\lambda).$$
The gauge $p_K$ is continuous and bounded above and below by positive multiples of the Euclidean norm. Thus on each bounded set the second minimum involves only finitely many lattice points. The continuous $\Lambda$-periodic function $d_{K,\Lambda}$ attains its maximum on a closed fundamental parallelepiped. Since $x\in sK+\Lambda$ if and only if $d_{K,\Lambda}(x)\le s$, we have
$$\mu(K,\Lambda)=\max_x d_{K,\Lambda}(x)
 =\max\{s>0:\text{some translate of }sK\text{ is hollow}\}.$$
Indeed, for $s>0$ the translate $sK-x$ is hollow precisely when $d_{K,\Lambda}(x)\ge s$, since $-\Lambda=\Lambda$.

Let $P,Q$ be convex bodies in $\R^n$ with $\mathbf 0\in\interior P$ and $\mathbf e_1,\ldots,\mathbf e_n\in P$. Put
$$A_0=\{\mathbf 0\},\qquad A_1=Q\cap\Z^n,\qquad A_j=\underbrace{A_1+\cdots+A_1}_{j}\quad(j\ge2).$$
We assume that
$$P\subseteq\conv A_1.$$
Since $\conv A_1\subseteq Q$, we have $\mathbf 0,\mathbf e_1,\ldots,\mathbf e_n\in A_1$ and $A_j\subseteq jQ$. We use $P$ to estimate the size of $\pi_d A_j$ and $Q$ to bound the exponents of the monomials in Section~\ref{lifting}.

For $1\le d\le n$ put
\begin{equation}\label{degrees}
 \delta_d=d!\min_{\pi_d}\frac{\vol_d(\pi_d P)}{\det(\pi_d\Z^n)},\qquad
 \lambda_d=\delta_d^{1/d}.
\end{equation}
The simplex on $\mathbf 0$ and any $d$ independent $\pi_d\mathbf e_i$ lies in $\pi_d P$. Its volume is at least $\det(\pi_d\Z^n)/d!$ by the lattice index formula. Thus $\lambda_d\ge1$. For $R=R(P,\Z^n)$,
$$g_d=g_d(R)=\max_{d\le k\le n}\lambda_k^{-1},\qquad L_n(R)=g_1+\sum_{d=1}^n g_d.$$

\begin{theorem}\label{translate}
For $P,Q$ as above,
$$\mu(Q,\Z^n)\le L_n(R(P,\Z^n)).$$
\end{theorem}

We prove Theorem~\ref{translate} in Sections~\ref{valuation}--\ref{lifting}. We first deduce Theorem~\ref{main} from it.

\begin{proof}[Proof of Theorem~\ref{main}]
Since both sides of \eqref{radius} are translation invariant, take $\mathbf 0\in\interior K$. Fix $c>0$ with $[-1,1]^n\subset cK$. For $M\ge c$ put
$$P=MK,\qquad Q=(M+c)K.$$

For $\mathbf x\in MK$ the unit cube $\lfloor\mathbf x\rfloor+[0,1]^n$ lies in $\mathbf x+[-1,1]^n\subseteq Q$. Its vertices belong to $A_1$, so $\mathbf x\in\conv A_1$.

By Theorem~\ref{translate} and homogeneity,
$$\frac{\mu(K,\Z^n)}{M+c}=\mu(Q,\Z^n)\le L_n(R(P,\Z^n))
  =\frac{L_n(R(K,\Z^n))}{M}.$$
For $L=L_n(R(K,\Z^n))$ this gives $M(\mu(K,\Z^n)-L)\le cL$ for all $M\ge c$, proving \eqref{radius}.
\end{proof}

The projection used in Section~\ref{variation} depends on the minimizing center. To choose one degree for all centers we need a count uniform in the projection. The projected generators we choose may span a sublattice of large index. We count sums in distinct cosets of this sublattice.

\begin{proposition}\label{lift}
There is an integer $b_*$ depending only on $P,Q$ such that for every projection $\pi_d$ and integer $j>b_*$,
\begin{equation}\label{images}
 d!\,\#\pi_d A_j\ge\delta_d(j-b_*)^d.
\end{equation}
\end{proposition}

\begin{proof}
Choose an integer $\Delta\ge\max_d\delta_d$. Write $m=\# A_1$, $M=m+\Delta$ and $b_*=\Delta+2nM$. Fix $\pi_d$ and put $S=\pi_d A_1$, $\Gamma=\pi_d\Z^n$. The set $S$ generates $\Gamma$. Choose $\mathbf v_1,\ldots,\mathbf v_d\in S$ spanning a parallelepiped of largest volume and put
$$\Pi=\sum_{i=1}^d[0,1)\mathbf v_i,\qquad L=\sum_{i=1}^d\Z\mathbf v_i,\qquad H=[\Gamma:L]=\frac{\vol_d(\Pi)}{\det\Gamma}.$$
In this basis each coordinate of each member of $S$ has modulus at most one by Cramer's rule. Since $\conv S$ contains both $\pi_d P$ and the simplex on $\mathbf 0,\mathbf v_1,\ldots,\mathbf v_d$,
$$d!\vol_d(\conv S)\ge\max\{\delta_d,H\}\det\Gamma.$$

Put $t=j-b_*$. Consider the tiles $\mathbf l+\Pi$, $\mathbf l\in L$, meeting $t\conv S$. We show that after shifting all these tiles by $M\sum_i\mathbf v_i$, each contains at least $\min\{H,\Delta\}$ points of $\pi_d A_j$.

Choose $\mathbf y\in(\mathbf l+\Pi)\cap t\conv S$ and write
$$\mathbf y=\sum_{\mathbf v\in S}t_{\mathbf v}\mathbf v,\qquad t_{\mathbf v}\ge0,\qquad \sum_{\mathbf v\in S}t_{\mathbf v}=t.$$
Put $\mathbf q=\sum_{\mathbf v\in S}\lfloor t_{\mathbf v}\rfloor\mathbf v$. By adding at most $\Delta-1$ members of $S$ to $\mathbf q$ we reach at least $\min\{H,\Delta\}$ cosets modulo $L$. Indeed, since $\mathbf 0\in S$, the set of cosets cannot decrease. If it stops growing, it is invariant under addition of every element of $S$ and hence equals $\Gamma/L$.

For each resulting sum $\mathbf p$ write $\mathbf p-\mathbf l=\sum_i u_i\mathbf v_i$. We have $|u_i|\le M$, since the contributions of $\mathbf y-\mathbf l$, $\mathbf q-\mathbf y$ and $\mathbf p-\mathbf q$ are bounded in modulus by $1,m$ and $\Delta-1$, respectively. Now
$$\mathbf p+\sum_{i=1}^d(M-\lfloor u_i\rfloor)\mathbf v_i\in\mathbf l+M\sum_{i=1}^d\mathbf v_i+\Pi.$$
This uses at most $t+\Delta-1+2dM\le j$ summands from $S$, and we may complete the sum with zeros. The cosets remain distinct.

The shifted tiles are disjoint and the original tiles cover $t\conv S$. Hence
$$\#\pi_d A_j\ge\min\{H,\Delta\}\,\frac{t^d\vol_d(\conv S)}{H\det\Gamma}.$$
Since $\min\{H,\Delta\}\max\{\delta_d,H\}\ge H\delta_d$, this gives \eqref{images}.
\end{proof}

\section{Minimization over orders of vanishing}\label{valuation}

We keep the notation of Theorem~\ref{translate}. For $z=(z_1,\ldots,z_n)\in X=(\C\setminus\{0\})^n$ and $\mathbf m\in\Z^n$ put $z^{\mathbf m}=\prod_l z_l^{m_l}$. Let
$$V_j=\Span_{\C}\{z^{\mathbf m}:\mathbf m\in A_j\},\qquad j\ge0.$$
By construction, products of $j$ elements of $V_1$ span $V_j$. Also $1,z_1,\ldots,z_n\in V_1$, so $V_j\subseteq V_{j+1}$.

We shall use changes of variables under which the volume of a small region is of order $h^{2A}$ and the moduli of finitely many functions $f$ are of orders $h^{v(f)}$, as $h$ tends to zero. We minimize the sum of $A$ and a function of the orders in finitely many spaces $V_j$. In Section~\ref{lifting} we use the orders at a minimum to compare the weighted volumes of a ball and a surrounding annulus. We first describe the changes of variables used to obtain $A$ and $v$.

\subsection{Orders and the filtration}
Let $U$ be a polydisc, that is, a product of open discs. We consider families of the form
\begin{equation}\label{form}
          g_h(y)=G(h^{a_1},\ldots,h^{a_p},y),\qquad a_i>0 ,
\end{equation}
where $G$ is analytic near $\{0\}\times U$ in the complex variables. Here and below analytic means locally given by convergent complex power series. The $a_i$ may be arbitrary positive real numbers, and we allow $p=0$. We may always shrink $U$ and take $h>0$ sufficiently small. Expanding in the first $p$ variables and collecting equal powers of $h$ gives
$$g_h(y)=\sum_\lambda h^\lambda g_\lambda(y).$$
Only finitely many exponents occur in each bounded interval. Denote the least exponent with coefficient not identically zero by $\nu(g)$, with value $+\infty$ for the zero family. After division by the lowest power there is locally uniform convergence to that coefficient by absolute convergence. This proves uniqueness by comparing the first differing terms. Restriction to a smaller polydisc leaves the order unchanged, since an analytic function vanishing on an open subset vanishes throughout the polydisc. Indeed, the set where all its derivatives vanish is open and closed.

We recall also why the local changes of variables used below have convergent expansions. Multiplication by $i$ acts on each coordinate plane as a quarter turn. The differential of an analytic map commutes with this rotation. The same holds for a local inverse given by the real inverse function theorem. Conversely, a continuously differentiable map with this property is analytic. To see this, take polar coordinates $y_j=r_j e^{i\theta_j}$ about a point. Each component $g$ satisfies $\partial_{\theta_j}g=i r_j\partial_{r_j}g$. Integration by parts in the angles gives, for its Fourier coefficients,
$$r_j\partial_{r_j}a_m=m_j a_m,\qquad a_m(r)=c_m\prod_j r_j^{m_j}.$$
Boundedness near the center excludes negative indices by letting one radius at a time tend to zero inside a small closed polydisc. The coefficients on the product of its boundary circles are bounded. Comparison with geometric series gives absolute convergence of $\sum_m c_m y^m$ on smaller polydiscs. Fourier uniqueness identifies this sum with $g$.

A \emph{test} is a family $F=(F_h)$ of maps from an $n$-dimensional polydisc $U$ to $\C^n$ whose components are of the form \eqref{form}. We require $F_h$ to be one-to-one for all sufficiently small $h>0$ and its complex Jacobian determinant $J_h$ in $y$ to be nonzero as a family. Put
$$A(F)=\nu(J_h),\qquad v(f)=\nu(f\circ F_h),\qquad W=F_0(U).$$
We call $A(F)$ the cost of $F$ and $W$ its \emph{center}. By the dimension of this parametrized center we mean the maximum complex rank of $DF_0$ on $U$. In particular a center has dimension zero if and only if it is a point. The map $F_0$ is obtained by setting the scale variables equal to zero. Throughout the minimization we consider only tests with $W\subset X$. Shrinking $U$ if necessary, we may then use Laurent polynomials $f$, since the reciprocals of the coordinates also have the form \eqref{form}.

For every nonzero polynomial $f$ (or Laurent polynomial in $X$) the order $v(f)$ is finite, since the image of $F_h$ contains an open set for small $h$. By multiplication and addition of the series, $v(fg)=v(f)+v(g)$ and $v(f+g)\ge\min\{v(f),v(g)\}$. Moreover,
\begin{equation}\label{center}
                     v(f)>0\quad\Longleftrightarrow\quad f|_W=0 .
\end{equation}
For example, if $F_h(y_1,y_2)=(1+hy_1,1+h^2y_1^2+h^3y_2)$, then $\det DF_h=h^4$, so $A(F)=4$ and $W=\{(1,1)\}$. We have $v(z_2-1)=2$ and $v(z_2-1-(z_1-1)^2)=3$.

\begin{lemma}\label{boxes}
Let $F$ be a test with center $W$, and let $f_l$ be finitely many nonzero polynomials. Every neighborhood of any point of $W$ contains, for all sufficiently small $h$, a subset of $F_h(U)$ of volume at least $c h^{2A(F)}$ on which $c h^{v(f_l)}\le |f_l|\le C h^{v(f_l)}$ for all $l$. Here $c,C>0$ may depend on the test, the functions and the neighborhood. The same holds for Laurent polynomials in $X$.
\end{lemma}

\begin{proof}
Near a preimage of the chosen point take a small closed polydisc with interior on which all leading coefficients, including that of $J_h$, are bounded away from zero in modulus. The assertion follows by uniform convergence and change of variables, since the real Jacobian determinant is $|J_h|^2$.
\end{proof}

For $u>0$ put
$$V_j^{\ge u}=\{f\in V_j:v(f)\ge u\},\qquad
 H_v(j,u)=\dim(V_j/V_j^{\ge u}).$$
For a fixed test these subspaces form a finite flag. A basis is \emph{adapted} if each subspace in the flag is spanned by part of the basis. For every $s>0$ we have
\begin{equation}\label{layers}
 Z_j(v,s):=\int_0^\infty se^{-su}H_v(j,u)\,du
       =\min_{\BB_j}\sum_{f\in\BB_j}e^{-sv(f)},
\end{equation}
where the minimum is over the bases of $V_j$. Indeed the elements of order less than $u$ span the quotient. Their number is $H_v(j,u)$ precisely when the remaining basis elements span $V_j^{\ge u}$. Thus equality for every $u$ characterizes adapted bases. Such bases exist, by extending bases along the flag. Any strict inequality persists on an interval of positive length. Integration gives \eqref{layers} and shows that exactly the adapted bases attain the minimum. Since $1\in V_j$,
$$1\le Z_j(v,s)\le\dim V_j.$$

Given distinct positive degrees $J_i$ with weights $c_i>0$, we minimize over tests with center in $X$ the function
\begin{equation}\label{objective}
 \FF(F)=A(F)+\sum_i\frac{c_i}{J_i}\log Z_{J_i}(v,J_i).
\end{equation}
We allow the empty list, for which the minimum is zero. We call the center of any minimizing test a \emph{minimizing center}. For a choice $\BB$ of bases in the listed degrees let $\FF_{\BB}$ denote the expression in \eqref{objective} with each $Z_{J_i}$ replaced by the sum for this basis. Thus $\FF\le\FF_{\BB}$, with equality precisely when all these bases are adapted.

For a center $W$ write $H_W(j)=\dim(V_j|_W)$. By \eqref{center} this counts the elements of order zero in an adapted basis. We shall need to pass from a bound on $H_W(B)$ at every minimum to a bound on $H_v(B,u)$ near the minimum, for some fixed $u>0$. To this end we describe the possible orders for a finite list of polynomials, allowing the list to vary.

\subsection{Simultaneous orders of polynomials}

In this subsection we allow arbitrary centers in $\C^n$.

For a list $f=(f_l)$ of nonzero ordinary polynomials on $\C^n$, call finite nonnegative data $(A,v)$ feasible if, along some sequence $h\downarrow0$, measurable sets $E_h$ in a fixed bounded set satisfy
\begin{equation}\label{regional}
 |E_h|\ge h^{2A+o(1)},\qquad |f_l|=h^{v_l+o(1)}
 \quad\text{uniformly on }E_h .
\end{equation}
Here $|E_h|$ denotes $2n$-dimensional real volume. Increasing $A$ preserves feasibility.

For a nonconstant polynomial $f$ of degree $D$ we have, on any fixed bounded set,
\begin{equation}\label{smallset}
 \vol\{|f|\le h^L\}\le C h^{2L/D}\qquad(L>0).
\end{equation}
Indeed, choose a direction on which the highest homogeneous part is nonzero. On each line in this complex direction, the set is contained in at most $D$ discs of radius $O(h^{L/D})$, by factoring the polynomial. Integration gives \eqref{smallset}. Comparing with \eqref{regional} for every $0<L<v_l$ gives
$$v_l\le A\deg f_l.$$
This also holds for a nonzero constant, whose order is zero.

We first record how to follow the roots of a monic polynomial on a small polydisc.

\begin{lemma}\label{roots}
Suppose the coefficients of a monic polynomial are of the form \eqref{form}. On some smaller nonempty parameter polydisc all roots have this form, allowing additional positive exponents.
\end{lemma}

\begin{proof}
First observe that for finite $0\le c\le\nu(g)$, division by $h^c$ preserves this form if we allow additional positive exponents. Indeed, discard the finitely many groups below $c$, which sum to zero. For $p>0$ choose an integer $N$ with $N\min_i a_i>c$. Divide terms of degree less than $N$ in the scale variables individually. Group the remaining terms according to a monomial factor of degree $N$, taking the first in a fixed order if there is a choice. Factoring it out leaves convergent series, and dividing the factor by $h^c$ leaves a positive power. The case $p=0$ is immediate.

For a monic polynomial with coefficients of the form \eqref{form}, we now argue by induction on its degree $m$, starting with degree one. Translate to remove the next-to-leading coefficient, obtaining
$$w^m+\sum_{j=2}^m a_j(h,y)w^{m-j}.$$
If all $a_j$ vanish identically we are done. Otherwise put $c=\min_j\nu(a_j)/j$ and $w=h^c z$. After division by $h^{mc}$ all coefficients still have form \eqref{form}. For an index attaining the minimum, $h^{-jc}a_j$ has order zero. Choose a parameter at which its limit is nonzero. The limiting polynomial has at least two distinct roots, since a single repeated root would be zero.

Split it there into two coprime monic factors $P_1,P_2$. Multiplication on the two spaces of monic factors of fixed degrees has differential
$$(R_1,R_2)\mapsto R_1P_2+P_1R_2,\qquad \deg R_i<\deg P_i.$$
Coprimality gives injectivity and dimensions agree. The real inverse function theorem gives a local inverse. Its differential commutes with multiplication by $i$, so the inverse is analytic as observed above. Treating the powers of $h$ as independent variables near zero and then substituting them gives two factors with coefficients of form \eqref{form}. Apply the induction on the degree to the two factors successively, shrinking the parameter polydisc, and undo the scaling and translation.
\end{proof}

Write $C(f)$ for the set of feasible tuples $(A,v)$ in \eqref{regional}. For example, for $f=(z,z-1)$ in one variable,
$$C(f)=\{v_1=0,\ 0\le v_2\le A\}\cup\{v_2=0,\ 0\le v_1\le A\}.$$
Indeed, at most one order can be positive, and for a positive order $v$ we may take the annulus with radii $h^v$ and $2h^v$ about the corresponding root.

\begin{theorem}\label{orders}
For any list $f$ of nonzero polynomials on $\C^n$, the set $C(f)$ is closed. For fixed $n$, length of the list and degree bound, only finitely many sets $C(f)$ occur. For every $(A,v)\in C(f)$ there is a test of cost at most $A$ giving all the orders $v_l$ simultaneously.
\end{theorem}

\begin{proof}
We induct on $n$. Constants have order zero and may be omitted. For a list consisting only of constants, including the case $n=0$, we need only $A\ge0$ and may take the identity test.

Choose a last direction on which the highest homogeneous part of each polynomial is nonzero. By a linear change and scalar normalizations we may take $f_l(x,z)$, $1\le l\le s$, monic in $z$ of degree $d_l$, where $x\in\C^{n-1}$. These operations preserve orders and costs and change volume by a fixed factor.

For each $x$ list the roots of $\prod_l f_l$ with multiplicity as $\alpha_1,\ldots,\alpha_m$. They are bounded on bounded base sets. Write $\|\cdot\|$ for the maximum modulus of the coefficients of a polynomial. For $r>0$ put $M_{al}=\|f_l(x,\alpha_a+rw)\|$, taking coefficients in $w$. If $\alpha_a$ is a nearest root to $z$ and $r=|z-\alpha_a|>0$, then simultaneously for all $l$,
\begin{equation}\label{nearest}
 3^{-d_l}M_{al}\le |f_l(x,z)|\le(d_l+1)M_{al}.
\end{equation}
The upper bound follows by evaluation. For $|w|=1$,
$$|\alpha_a+rw-\alpha_i|\le2r+|z-\alpha_i|\le3|z-\alpha_i|.$$
Multiply over the roots of $f_l$ and take Fourier coefficients on the circle to obtain the lower bound.

We want to retain all $s$ orders at the same root when passing to one fewer variable. For instance, for $z(z-x)$ and $z-x^2$ with $|x|=h^{a+o(1)}$, $a>0$, take $r=h^{u+o(1)}$ with $u>2a$. The pairs of orders at nearest roots $0,x,x^2$ are respectively
$$(a+u,2a),\qquad(a+u,a),\qquad(3a,u).$$
Choosing the two entries separately could give $(a+u,u)$, which does not occur.

For $U=(U_1,\ldots,U_s)$ put $T_{al}=U_l f_l(x,\alpha_a+w)$. To detect a root giving all the prescribed orders $v_1,\ldots,v_s$, introduce $Y$ in the product
\begin{equation}\label{product}
 \prod_{a=1}^m\left(1+\sum_{l=1}^s T_{al}^{s+1}
                    +Y\prod_{l=1}^s T_{al}\right)
    =\sum_{\mu,j,k}c_{\mu jk}(x)U^\mu w^jY^k .
\end{equation}
By symmetry in the roots the coefficients are polynomials in $x$ of degree at most $m(s+1)\max_l d_l$. Indeed, this bounds the total degree in $x$ and the roots before elimination. Expressing a symmetric polynomial in the elementary symmetric functions preserves this bound if the $i$th one has weight $i$. Up to sign it is the coefficient of $z^{m-i}$ in $\prod_l f_l$, of degree at most $i$ in $x$. Let $c$ be the list of nonzero coefficient polynomials.

Along a sequence $h\downarrow0$ let $x$ and $r>0$ vary in bounded sets. Suppose
$$r=h^{u+o(1)},\qquad |c_{\mu jk}(x)|=h^{\kappa_{\mu jk}+o(1)},\qquad M_{al}=h^{b_{al}+o(1)}$$
with finite exponents, omitting identically zero coefficients. We call these exponents the orders of the corresponding quantities. Put
$$\omega_{\mu jk}=\kappa_{\mu jk}+ju-\mu\cdot v,\qquad
  \omega_*=\min_{\mu,j,k}\omega_{\mu jk}.$$
We claim that
\begin{equation}\label{identity}
 \max\{k:\omega_{\mu jk}=\omega_*\text{ for some }\mu,j\}
      =\#\{a:b_{al}=v_l\text{ for all }l\}.
\end{equation}

Substitute $rw$ for $w$ and $h^{-v_l}U_l$ for $U_l$ in \eqref{product}. For a fixed root write $\delta_l=b_{al}-v_l$. In its factor the parts independent of $Y$ and linear in $Y$ have coefficient norms of orders
$$p_a=(s+1)\min(0,\delta_1,\ldots,\delta_s),\qquad
  q_a=\delta_1+\cdots+\delta_s,$$
respectively. The powers $U_l^{s+1}$ are distinct, and orders of coefficient norms add under multiplication. To see the latter, normalize each factor to have coefficient norm one. For bounded degrees and a fixed number of factors and variables, compactness bounds the norm of the product above and away from zero, since a product of nonzero polynomials is nonzero.

Now $p_a/(s+1)$ and $q_a/(s+1)$ are the minimum and the mean of the same $s+1$ numbers. Thus $p_a\le q_a$, with equality precisely when every $\delta_l=0$. Put $I=\{a:p_a=q_a\}$. Choosing the linear part in $Y$ for the factors indexed by $S$ and the constant part for all others gives a term of degree $|S|$ in $Y$ and order
$$\sum_a p_a+\sum_{a\in S}(q_a-p_a).$$
The least order is $\sum_a p_a$, attained for $S=\varnothing$. For $|S|>|I|$ the order is larger. For $|S|=|I|$ only $S=I$ gives the least order, so its contribution cannot cancel. This proves \eqref{identity}.

Thus we need only check whether a term of least weight contains $Y$. The coefficient of $Y^m$ in \eqref{product} is nonzero, since each $f_l$ is monic in its last variable. We claim that for nonnegative $A,v$, $(A,v)\in C(f)$ if and only if some $u,\kappa$ satisfy
\begin{equation}\label{basecones}
 0\le u\le A,\qquad (A-u,\kappa)\in C(c),\qquad
 \min_{\mu,j,k:\,k\ge1}\omega_{\mu jk}=\omega_* .
\end{equation}

For necessity, start with \eqref{regional}. At each point use the distance $r$ to the nearest root. This distance is continuous by continuity of the multiset of roots. Choose $L$ large enough and discard the points where $r<h^L$ or any nonzero $c_{\mu jk}$ has modulus below $h^L$. By the area of $m$ discs in each fiber and by \eqref{smallset} on the base, the loss is less than $h^{2A+1}$ for small $h$. The logarithmic ratios of the remaining quantities are bounded. Divide their ranges into intervals of length $|\log h|^{-1/2}$. Among the resulting sets take one of largest volume and then a compact subset of at least half its volume. The number of sets is bounded by a power of $|\log h|$, so the volume is still at least $h^{2A+o(1)}$.

For each $h$ take one point of this compact set and list a nearest root first. The $M_{al}$ there are bounded above and at least $r^{d_l}$. Along one subsequence we therefore obtain orders $b_{al}$ at these points and orders $u,\kappa_{\mu jk}$ for $r$ and the nonzero $c_{\mu jk}$ uniformly on the chosen sets, since the intervals shrink. Each fiber is contained in $m$ discs of radius $h^{u+o(1)}$, so the projection has volume at least $h^{2(A-u)+o(1)}$. Thus $A-u\ge0$ and $(A-u,\kappa)$ is feasible on the base. At the selected points \eqref{nearest} gives $b_{1l}=v_l$ for every $l$. Now \eqref{identity} gives the last condition in \eqref{basecones}.

Conversely, assume \eqref{basecones}. By induction we have a test $x=X_h(y)$ of cost at most $A-u$ realizing the orders $\kappa$ for $c$. By Lemma~\ref{roots}, after shrinking the polydisc we can follow all roots $\alpha_{a,h}(y)$ over this test. Write
$$f_l(X_h(y),\alpha_{a,h}(y)+h^u w)
       =\sum_{j=0}^{d_l}g_{alj,h}(y)w^j,\qquad
  \widetilde b_{al}=\min_j\nu(g_{alj}).$$
The coefficient of $w^{d_l}$ is $h^{ud_l}$, so $\widetilde b_{al}$ is finite. Since distinct powers of $w$ cannot cancel identically, $\widetilde b_{al}$ is the order of the family on the left in the parameters $(y,w)$.

Choose a single $y_0$ at which the leading coefficients of all the nonzero families $g_{alj,h}$ and $c_{\mu jk}(X_h(y))$ are nonzero. This is possible since their product is analytic and does not vanish identically. At $x=X_h(y_0)$ and $r=h^u$, the $M_{al}$ have orders $\widetilde b_{al}$ and the coefficient polynomials have orders $\kappa_{\mu jk}$. By \eqref{basecones} and \eqref{identity} there is a fixed index $a$ with $\widetilde b_{al}=v_l$ for every $l$. Take $\alpha_h(y)=\alpha_{a,h}(y)$ on the whole polydisc. Since $w$ is now a free parameter, no nearest root condition is needed.

The map
$$F_h(y,w)=(X_h(y),\alpha_h(y)+h^u w)$$
is one-to-one and its Jacobian determinant is $h^u\det DX_h$. Undoing the linear change gives the desired test of cost at most $A$. Its data are feasible by Lemma~\ref{boxes}, proving the claim.

To see that $C(f)$ is closed, take a convergent sequence of feasible tuples and choose $u,\kappa$ as in \eqref{basecones} for each tuple. These parameters are bounded since $0\le u\le A$ and $0\le\kappa_{\mu jk}\le(A-u)\deg c_{\mu jk}$ by \eqref{smallset}. Pass to a convergent subsequence of the parameters. By induction $C(c)$ is closed, and the two minima in the last condition of \eqref{basecones} are continuous. Hence the limiting tuple is feasible. Finally, the bounds on the number and degrees of the coefficient polynomials leave only finitely many choices for their index set and, by induction, for $C(c)$. These data determine $C(f)$ by \eqref{basecones}.
\end{proof}

\subsection{Minima and ranks}
We return to tests with center in $X$.

\begin{lemma}\label{finite}
The minimum in \eqref{objective} is attained. Let $B,N$ be positive integers. Suppose some listed degree $J$ satisfies $J\ge B$. If $H_W(B)<N$ for every minimizing center $W$, there exist $\eta,\gamma>0$ such that
\begin{equation}\label{stable}
 \FF(F)\le\min\FF+\eta\quad\Longrightarrow\quad H_v(B,\gamma)<N .
\end{equation}
\end{lemma}

\begin{proof}
We may assume the list is nonempty. Put $m=\max_{\mathbf a\in A_1}\|\mathbf a\|_\infty$. For any ordered bases $\BB$ in the listed degrees, multiplying each element in degree $j$ by $(z_1\cdots z_n)^{jm}$ gives a polynomial of degree at most $2njm$. Adjoin the coordinates $z_1,\ldots,z_n$ to the list of polynomials and prescribe order zero for them. Denote by $C_{\BB}$ the resulting set of feasible costs and orders of the basis elements. By Theorem~\ref{orders} these sets are closed and only finitely many occur. Every tuple can be realized with at most the given cost by a test with center in $X$. Indeed, the product of the limiting coordinates is nonzero on a smaller polydisc, where we may divide out the monomials. Conversely, every test with center in $X$ gives feasible data by Lemma~\ref{boxes}.

On each $C_{\BB}$ minimize the continuous function
\begin{equation}\label{conemin}
 A+\sum_i\frac{c_i}{J_i}\log\sum_{f\in\BB_{J_i}}e^{-J_i v(f)} .
\end{equation}
Each basis spans the constant one, so at least one order in each sum is zero. Thus a bound on \eqref{conemin} bounds $A$, and hence all orders by the estimate following \eqref{smallset}. The sublevel sets are compact. Taking the least of the minima over the finitely many sets gives $\inf\FF$. Indeed, each test with adapted bases gives a tuple with the same value, and each tuple gives a test with value at most \eqref{conemin}. At the overall minimum the realizing test must therefore have cost $A$ and the given bases must be adapted.

For the second assertion restrict the bases of $V_J$ to those whose first $\dim V_B$ elements span $V_B$. Every test still admits adapted bases. Indeed, $V_B\subset V_J$ has the induced filtration, so at each step we may extend a basis of the corresponding quotient of $V_B$ to one for $V_J$ and lift the added vectors. Conversely, for any such adapted basis these first elements are adapted to $V_B$, by intersecting the members of the flag with $V_B$.

We may assume $N\le\dim V_B$. At every overall minimum the number of zero orders among the first $\dim V_B$ positions is $H_W(B)<N$. Hence the $N$-th smallest order among these positions is positive. This is a continuous function of the tuple. By compactness of the sublevel sets and finiteness of the collection of sets $C_{\BB}$, it exceeds some $\gamma>0$ whenever \eqref{conemin} is within some $\eta>0$ of the minimum over the collection. Applying this to adapted bases gives \eqref{stable}.
\end{proof}

\section{Reduction to point centers}\label{variation}

We shall choose the degrees and weights in \eqref{objective} so that every minimizing center is a point. Fix a test with center $W$ of dimension $d>0$. We use the variation argument of \cite[Sections~5.1--5.3]{OAI} to relate the cost of varying this test in $d$ directions to the growth of $H_W(j)$. Recall that $\lambda_d$ in \eqref{degrees} depends only on $P$ and $d$.

\subsection{Restriction in finite degree}
For the restriction estimate we use only that $d$ of the coordinate functions on $W$ have independent differentials somewhere. There may be more than $d$ algebraically independent coordinates.

\begin{lemma}\label{restriction}
For any integer $B>b_*$ there is a projection $\pi_d$ such that
$$H_W(B)\ge\#\pi_d A_B,\qquad \big(d!H_W(B)\big)^{1/d}\ge\lambda_d(B-b_*).$$
\end{lemma}

\begin{proof}
Choose $d$ coordinates with independent differentials at a point of rank $d$ of $F_0$. Their joint range contains an open set, so they satisfy no nonzero polynomial relation on $W$. Extend them to a maximal algebraically independent subset of the coordinates, say $z_1,\ldots,z_e$ after reordering. We shall assign orders to the coordinates on $W$ using Lemma~\ref{roots}.

Consider the functions $h^b g_h$, where $b\in\R$ and $g_h$ has the form \eqref{form} without the parameters $y$. We identify functions agreeing for all sufficiently small $h>0$. They form a field. Indeed, for sums we factor out the smaller power of $h$. By the division argument in Lemma~\ref{roots}, every nonzero element is $h^\gamma$ times a family of the form \eqref{form} with nonzero constant term, whose reciprocal has the same form. We call $\gamma$ its order.

In particular, every element of nonnegative order has the form \eqref{form}. Every monic polynomial $z^m+\sum_{k=1}^m a_k z^{m-k}$ of positive degree over this field has a root in it. Choose $c\ge0$ so that all $h^{kc}a_k$ have nonnegative order. For $w=h^c z$ the new monic polynomial has these families as coefficients, so Lemma~\ref{roots} applies.

Regard the coordinates on $W$ as functions of the parameters of $F_0$. Choose positive $r_1,\ldots,r_e$ linearly independent over $\Q$. Sending $z_i$ to $h^{r_i}$ for $i\le e$ embeds $\C(z_1,\ldots,z_e)$ into the above field, since distinct monomials have distinct orders. Extend this embedding one coordinate at a time. Each remaining coordinate is algebraic over the preceding field. Send it to a root of its monic minimal polynomial with the coefficients already mapped. This extends the embedding since the minimal polynomial remains irreducible over the image of the preceding field. By polynomial division it generates all relations of the chosen root over that field.

Each $z_i$ is nonzero on $W$. Let $\gamma_i$ be the order of its image, so $\gamma_i=r_i$ for $i\le e$. Extend $r_1,\ldots,r_e$ to a basis of the rational span of $\gamma_1,\ldots,\gamma_n$. Form a rational matrix $T$ whose $i$th column consists of the first $d$ coordinates of $\gamma_i$ in this basis. The first $d$ columns form the identity. Orthogonal projection $\pi_d$ onto the row space of $T$ has $\ker\pi_d=\ker T$, a lattice subspace since $T$ is rational. The vector $T\mathbf m$ gives the first $d$ coordinates of the order $\sum_i m_i\gamma_i$ of the image of $z^{\mathbf m}$. Thus distinct projections give distinct orders. Choosing one representative of each point of $\pi_d A_B$ gives independent monomials on $W$, since in any nontrivial relation the term of least order could not cancel. Proposition~\ref{lift} gives the second assertion.
\end{proof}

\subsection{Tangential degrees}
We now vary $F$ at a point of its center. Choose a parameter at which $F_0$ has rank $d$ and the leading coefficient of $J_h$ is nonzero. This is possible since a nonzero minor and this coefficient are analytic and neither vanishes identically. Choose $d$ coordinate functions with independent differentials there and subtract their values at this point. Denote the resulting elements of $V_1$ by $l_1,\ldots,l_d$. Their pullbacks by $F_0$ can be taken as the last $d$ local parameters $w_1,\ldots,w_d$. Complete them to parameters $(u,w)$ centered at the chosen point.

This change of variables is independent of $h$. It preserves $A(F)$ and all the orders. Shrinking the polydisc leaves all restriction ranks unchanged by the identity theorem. Since the rank of $F_0$ is at most $d$ and the chosen outputs have differentials $dw_1,\ldots,dw_d$, all the other outputs have zero $u$ derivatives. Thus $F_0$ depends only on $w$.

Expand $f\circ F_h$ in terms
$$c_{\lambda,\alpha,\beta}h^\lambda u^\alpha w^\beta.$$
Denote exponents by $(p,\beta)$, where $p=(\lambda,\alpha)$, and write $\ell(p)=\lambda$ and $|\beta|=\sum_j\beta_j$. We order the monomials first by $\ell(p)$, then by $|\beta|$, breaking ties lexicographically in $(\alpha,\beta)$. The initial monomial is the least monomial with nonzero coefficient. The resulting order is a well-order since the positive weights generate only finitely many values in a bounded interval. Initial exponents add under multiplication.

Let $\GG_j$ consist of all initial exponents of nonzero functions in $V_j$. Representatives of the distinct exponents form an adapted basis. Indeed, distinct initial terms give independence. If a function remains to be expressed, subtract a scalar multiple of the corresponding representative to cancel its initial term and repeat. This process terminates since independence bounds the number of possible exponents by $\dim V_j$. The same elimination respects the first weight. Suppressing $v$ in \eqref{layers}, we obtain
$$Z_j(s)=\sum_{(p,\beta)\in\GG_j}e^{-s\ell(p)}.$$
We call $|\beta|$ the \emph{tangential degree} of the initial monomial with exponent $(p,\beta)$. It measures the total degree in the last $d$ variables and is defined even when the function restricts to zero on $W$. With the test, coordinates and order fixed, put
$$T_J=\frac{1}{Z_J(J)}\sum_{(p,\beta)\in\GG_J} e^{-J\ell(p)}|\beta|.$$

\begin{lemma}\label{firstvar}
If $F$ minimizes \eqref{objective}, then
\begin{equation}\label{upper}
 d\ge\sum_i c_i T_{J_i}.
\end{equation}
\end{lemma}

\begin{proof}
Replace $F_h(u,w)$ by $F_h(u,h^\eps w)$, where $\eps>0$. This is again a test in $X$. Its Jacobian determinant is $h^{d\eps}J_h(u,h^\eps w)$. The leading coefficient of the old determinant is nonzero at the origin, so $A(F)$ increases by exactly $d\eps$.

For all sufficiently small $\eps>0$ a representative of $(p,\beta)$ has new value
$$\ell(p)+\eps|\beta|.$$
Indeed the next possible exponent of $h$ above $\ell(p)$, if any, is separated from it by a positive gap. Among terms of weight $\ell(p)$ the least increase is $\eps|\beta|$. Terms tied in this comparison have distinct parameter monomials, so their sum does not vanish identically.

Use the chosen representatives as fixed bases $\BB$ in the listed degrees. There are only finitely many representatives needed here, so one range of $\eps$ suffices for all. For the perturbed test $F^\eps$ we have
$$\FF_{\BB}(F^\eps)\ge\FF(F^\eps)\ge\FF(F)=\FF_{\BB}(F).$$
The right derivative of $\FF_{\BB}(F^\eps)$ at zero is therefore nonnegative. This gives \eqref{upper}, since the derivative of the logarithmic term of degree $J_i$, including its factor $c_i/J_i$, is $-c_iT_{J_i}$.
\end{proof}

\subsection{A lower bound for the mean tangential degree}
For an integer $B>b_*$ put
$$N_D=\binom{B+D+1}{D+1}\quad(1\le D\le n),\qquad \rho_B=\frac{B-b_*}{B+n}.$$
We use the same restriction rank in degree $B$ both to exclude large dimensions and to control the filtration at the next step. By Lemma~\ref{restriction},
\begin{equation}\label{sigma}
 \sigma_B(W):=\frac{(d!H_W(B))^{1/d}}{B+n}\ge\rho_B\lambda_d.
\end{equation}
In what follows we take $\rho_B\ge1/2$. The factor $\rho_B$ accounts for the loss of $b_*$ summands in \eqref{images} and the use of up to $n$ additional factors below.

\begin{lemma}\label{gain}
Fix $1\le D\le n$ and $\gamma>0$. There is a constant $C=C(B,\gamma,Q)$ such that for all tests with $d>0$ and $H_v(B,\gamma)<N_D$ and all choices of tangential parameters,
\begin{equation}\label{uniform}
T_J\ge d\,\sigma_B(W)\frac{J-C}{D+1}\qquad(J\ge1).
\end{equation}
\end{lemma}

\begin{proof}
We estimate the ratio
$$S_J=\frac{\sum_{j=0}^J Z_j(J)}{Z_J(J)}$$
in two ways, using the same parameter $J$ in every degree. We first show that
\begin{equation}\label{backward}
S_J\le B+n+1+\frac{T_J+d/2}{d\,\sigma_B(W)} .
\end{equation}
For $p$ fixed let
$$G_p(j)=\{\beta:(p,\beta)\in\GG_j\},\qquad
 b_p(j)=\big(d!\,\#G_p(j)\big)^{1/d}.$$
We have $\#G_0(B)=H_W(B)$. Indeed, at $h=0$ only the parameters $w$ remain. Every lift of a nonzero restriction has initial exponent $(0,\beta)$ with $\beta$ determined by that restriction, and all such exponents arise in this way. Elimination in the restriction space gives the equality. Also
$$\{0,1\}^d\subset G_0(d),$$
by taking square-free products of the $l_j$ and completing the degree with the constant one.

Fix $p$ and write $b_j=b_p(j)$ and $b=b_J$. Multiplication by $1$ gives $G_p(j)\subseteq G_p(j+1)$. Put $h_0=B+n$. If $b_j>0$, multiplication of initial monomials gives
$$G_p(j+h_0)\supseteq G_p(j)+G_0(B)+\{0,1\}^d,$$
since $B+d\le h_0$. Adding $[0,1]^d$ to the left allows us to add a copy of $[0,1]^d$ to each of the first two sets on the right. Indeed, $\{0,1\}^d+[0,1]^d=[0,2]^d$. Enlarging a finite lattice set by the unit cube gives volume equal to its cardinality. Brunn--Minkowski therefore yields
\begin{equation}\label{step}
 b_{j+h_0}\ge b_j+(d!H_W(B))^{1/d}=b_j+h_0\sigma_B(W).
\end{equation}
Writing $\sigma=\sigma_B(W)$, we obtain for $j\le J$ with $b_j>0$
$$b\ge b_j+h_0\sigma\left\lfloor\frac{J-j}{h_0}\right\rfloor\ge b_j+\sigma(J-j-h_0).$$
Thus $b_{J-h_0-a}\le(b-\sigma a)_+$ for $1\le a\le J-h_0$, where $x_+=\max\{x,0\}$. Bounding the terms with $J-j\le h_0$ by $b^d$ and comparing a decreasing function with its integral gives
\begin{equation}\label{backwards}
 \sum_{j=0}^J b_j^d\le(h_0+1)b^d+\sum_{a\ge1}(b-\sigma a)_+^d
 \le(h_0+1)b^d+\frac{b^{d+1}}{(d+1)\sigma}.
\end{equation}
To estimate the last term integrate $\sum_i x_i$ over $G_p(J)+[0,1]^d$. Among sets of the same volume in the positive orthant this integral is least on the simplex $\sum_i x_i\le b$, since transferring volume outside that sublevel set can only increase the integral. Thus
$$\sum_{\beta\in G_p(J)}(|\beta|+d/2)\ge\frac{d}{d+1}\frac{b^{d+1}}{d!}.$$
Multiply \eqref{backwards} by $e^{-J\ell(p)}/d!$ and sum over $p$. For each $p$ this weight is the same in all degrees $j\le J$. Using the last estimate and dividing by $Z_J(J)$ gives \eqref{backward}.

We now use $H_v(B,\gamma)<N_D$ to bound $S_J$ from below. Let $m=\dim V_1$.
Fix $0<u\le\gamma$. Put $I_j=V_j^{\ge u}$ and $r_j=H_v(j,u)$. Then $V_1 I_j\subset I_{j+1}$, since all orders are nonnegative, and $r_B<N_D$. We claim that for $J>mB$,
\begin{equation}\label{countback}
 \sum_{j=0}^J r_j\ge\left(1+\frac{J-mB}{D+1}\right)r_J .
\end{equation}

Number the $m$ monomials in $V_1$. Products of $j$ of them span $V_j$. Index the products by their multiplicity vectors $\alpha\in\Z_{\ge0}^m$ of sum $j$, and take them in lexicographic order. Retain a product if its image in $V_j/I_j$ lies outside the span of the preceding images. There are $r_j$ retained vectors in degree $j$. Taken over all degrees they form a set closed under decreasing any coordinate. Indeed, a relation expressing a product in terms of earlier ones remains such a relation after multiplication by any of the generators.

Each retained vector has at most $D+1$ coordinates at least $B$. Otherwise, on some $D+2$ coordinates all vectors of sum $B$ would be retained, giving $r_B\ge N_D$.

For each retained vector $\alpha$ of degree $J$, number the positions with $\alpha_i\ge B$ in increasing order. If $i$ is the $p$th such position, form the pairs
$$(p,\alpha-l\mathbf e_i),\qquad 1\le l\le\alpha_i-B.$$
The second entry is retained. Its degree determines $l$, and its positions with entries at least $B$ are unchanged. Thus $p$ determines $i$ and we recover $\alpha$. Each original vector contributes $\sum_i(\alpha_i-B)_+\ge J-mB$ pairs. Since $p$ has at most $D+1$ possible values,
$$(J-mB)r_J\le (D+1)\sum_{j<J}r_j .$$
Adding the last level gives \eqref{countback}.

Integrate \eqref{countback} over $(0,\gamma]$ against $Je^{-Ju}\,du$. By \eqref{layers} the omitted tail in degree $J$ is at most $e^{-J\gamma}\dim V_J$. Since $Z_J(J)\ge1$,
$$S_J\ge\left(1+\frac{J-mB}{D+1}\right)(1-e^{-J\gamma}\dim V_J).$$
Enclosing $Q$ in a cube gives $\dim V_J\le C_QJ^n$ for $J\ge1$. Hence $Je^{-J\gamma}\dim V_J\le C_\gamma:=C_Q(n+1)!/\gamma^{n+1}$ by the exponential series. Since $mB\ge D+1$ and $\sigma_B(W)\ge\rho_B\lambda_d\ge1/2$, we obtain for $J>mB$, using \eqref{backward},
$$\frac{J-mB-C_\gamma}{D+1}\le S_J\le B+n+2+\frac{T_J}{d\,\sigma_B(W)}.$$
Thus $C=mB+C_\gamma+(n+1)(B+n+2)$ suffices in \eqref{uniform}, also for $J\le mB$ since $T_J\ge0$.
\end{proof}

\subsection{Successive bounds on the dimensions of minimizing centers}
Recall that $g_D=\max_{D\le d\le n}\lambda_d^{-1}$ and set $g_{n+1}=0$. We add one degree at a time. At each step we choose the new degree large enough for two purposes. Its contribution to the variation must be sufficiently large, and its contribution to the function being minimized must be sufficiently small to preserve the previous rank bounds.

\begin{proposition}\label{point}
For every $b>L_n(R)$, there is a list of weighted degrees for which every minimizing center is a point of $X$ and
$$\sum_i c_iJ_i=b.$$
We need at most as many degrees as there are distinct values among $g_1,\ldots,g_n$.
\end{proposition}

\begin{proof}
Put $\theta=L_n(R)/b<1$. Choose a single integer $B>b_*$ so large that
\begin{equation}\label{largeB}
 \rho_B>\max\{\theta,1/2\},\qquad B>(n+1)\lambda_n^n,\qquad \#A_B<\binom{B+n+1}{n+1}.
\end{equation}
This is possible since $\rho_B$ tends to one and $\#A_B\le C_Q B^n$. We need only consider the indices
$$\mathcal D=\{D:1\le D\le n,\ g_D>g_{D+1}\}.$$
Indeed,
$$\sum_{D\in\mathcal D}(D+1)(g_D-g_{D+1})=g_1+\sum_{d=1}^n g_d=L_n(R).$$
Put
$$a_D=\frac{D+1}{\theta}(g_D-g_{D+1})\qquad(D\in\mathcal D).$$
Thus $\sum_{D\in\mathcal D}a_D=b$. Starting with the empty list, we choose degrees $J_D>B$ of weights $c_D=a_D/J_D$ in decreasing order of $D\in\mathcal D$, beginning with $D=n$.

At the beginning of step $D$, suppose we have $\eta>0$ and $\gamma_k>0$ for $k\in\mathcal D$, $k\ge D$ such that
\begin{equation}\label{retain}
 \FF(F)\le\min\FF+\eta\quad\Longrightarrow\quad
 H_v(B,\gamma_k)<N_k\quad(k\in\mathcal D,\ k\ge D).
\end{equation}
For $D=n$ this holds with $\eta=\gamma_n=1$ since $\dim V_B<N_n$ by \eqref{largeB}.

Let $C$ be the constant in Lemma~\ref{gain} for $\gamma=\gamma_D$. Since $\rho_B>\theta$, we can choose $J_D>B$ larger than all preceding degrees and so large that
$$\rho_B(1-C/J_D)>\theta,\qquad 2a_D\log\dim V_1<\eta J_D.$$
For $d>0$ and $H_v(B,\gamma_D)<N_D$, \eqref{uniform} gives
\begin{equation}\label{contribution}
\frac{c_DT_{J_D}}d\ge\sigma_B(W)\frac{a_D}{D+1}(1-C/J_D)>\frac{\sigma_B(W)}{\rho_B}(g_D-g_{D+1}).
\end{equation}
Also $\dim V_J\le(\dim V_1)^J$ by multiplication, so the new function $\FF'$ satisfies
$$0\le\FF'(F)-\FF(F)\le\frac{a_D}{J_D^2}\log\dim V_{J_D}
 \le\frac{a_D}{J_D}\log\dim V_1<\eta/2.$$
In particular,
\begin{equation}\label{nest}
 \FF'(F)\le\min\FF'+\eta/2
 \quad\Longrightarrow\quad \FF(F)\le\min\FF+\eta .
\end{equation}

Suppose $\FF'$ has a minimizing test with center $W$ of dimension $d>0$. By \eqref{nest} and \eqref{retain} this test satisfies all the rank bounds for $k\in\mathcal D$, $k\ge D$. Thus \eqref{contribution}, with $k$ in place of $D$, holds for every one of the degrees chosen so far, using the same test and tangential parameters throughout. Applying Lemma~\ref{firstvar} at this minimum gives
\begin{equation}\label{sumgain}
 1\ge\sum_{\substack{k\in\mathcal D\\k\ge D}}\frac{c_kT_{J_k}}d
>\frac{\sigma_B(W)}{\rho_B}\sum_{\substack{k\in\mathcal D\\k\ge D}}(g_k-g_{k+1})
 =\frac{\sigma_B(W)}{\rho_B}g_D .
\end{equation}
Let $D'$ be the next index, with $D'=0$ if $D$ is the last. Then $g_{D'+1}=g_D$. If $d>D'$, \eqref{sigma} gives
$$\frac{\sigma_B(W)}{\rho_B}g_D\ge\lambda_d g_{D'+1}\ge1,$$
a contradiction. Hence every new minimizing center has dimension at most $D'$.

If $D'>0$ we also need a rank bound in degree $B$. For a positive-dimensional minimizing center, \eqref{sumgain} and $g_D\ge1/\lambda_n$ give
$$\frac{(d!H_W(B))^{1/d}}{B-b_*}=\frac{\sigma_B(W)}{\rho_B}<\lambda_n.$$
Consequently
$$H_W(B)<\frac{(B\lambda_n)^d}{d!}<\frac{B^{d+1}}{(d+1)!}<N_{D'},$$
where we used \eqref{largeB}, $\lambda_n\ge1$ and $d\le D'$. For a point $H_W(B)=1$. Since $J_D>B$, Lemma~\ref{finite} applied to $\FF'$ gives $\eta',\gamma_{D'}>0$ for this bound. By \eqref{nest}, taking $\min\{\eta',\eta/2\}$ as the new tolerance gives \eqref{retain} for the next step.

Thus all minimizing centers are points and $\sum_{D\in\mathcal D} c_DJ_D=\sum_{D\in\mathcal D}a_D=b$.
\end{proof}

\section[Proof of the covering bound]{Proof of Theorem~\ref{translate}}\label{lifting}

Fix $b>L_n(R)$. By Proposition~\ref{point} we can choose a list $(J_i,c_i)$ with $\sum_i c_iJ_i=b$ and a minimizing test $F_*$ whose center is a point $\zeta\in X$. We shall compare the mass of a ball about $\zeta$ with that of a surrounding annulus. If the covering radius exceeds $L_n(R)$, we can choose $b$ strictly between the two. The difference between the radius and $b$ will give a positive lower bound for the quadratic form in Lemma~\ref{approx} on the annulus, uniform in $h$.

Write $z_j=e^{x_j+i\theta_j}$. We use the flat metric and volume element in the coordinates
$$X=\R^n\times(\R/(2\pi\Z))^n,\qquad y=(x,\theta),\qquad dV=dx\,d\theta.$$
On compact subsets of $X$, $dV$ is comparable to ordinary volume in the $z$ coordinates.

\subsection{A ball and a surrounding annulus}
Put $A_*=A(F_*)$. In each $V_{J_i}$ choose a basis $\BB_i$ adapted to $F_*$ and containing $1$. Indeed, the functions of positive order form the hyperplane of functions vanishing at $\zeta$. We choose a basis along the filtration of this hyperplane and adjoin $1$. Write $a_f=\nu(f\circ F_{*,h})$ for each basis element $f$, indexed separately in each degree. For $0<h<1$ we divide $f$ by $h^{a_f}$ and put
\begin{equation}\label{scaled}
 Q_{i,h}=\sum_{f\in\BB_i}h^{-2a_f}|f|^2,\qquad
\rho_h=\prod_i Q_{i,h}^{-c_i}.
\end{equation}
The constant $1$ gives $Q_{i,h}\ge1$, so $0<\rho_h\le1$.

\begin{lemma}\label{mass}
For concentric open balls $U_0,U$ about $\zeta$ with $\overline U_0\subset U$ and $E=\overline U\setminus U_0$, there are $c,C,\delta>0$ such that
\begin{equation}\label{innerouter}
 \int_{U_0}\rho_h\,dV\ge c h^{2A_*},\qquad
 \int_E\rho_h\,dV\le C h^{2A_*+\delta}
\end{equation}
for all sufficiently small $h>0$.
\end{lemma}

\begin{proof}
By Lemma~\ref{boxes}, $U_0$ contains a set of volume at least $c' h^{2A_*}$ on which all the $Q_{i,h}$ are bounded above independently of $h$. This proves the first assertion.

If the second bound fails, we can choose $h_k\downarrow0$ for which the mass of $E$ is at least $h_k^{2A_*+1/k}$. Write $h=h_k$. Discard points where $|f|<h^L$ for some basis element. For sufficiently large fixed $L$ the volume lost is $O(h^{2A_*+1})$ by \eqref{smallset}, since the monomials clearing negative powers are bounded above and away from zero on $E$. The same holds for the mass lost since $\rho_h\le1$.

Divide the remaining bounded ranges of $\log|f|/\log h$ into intervals of length $|\log h|^{-1/2}$. The number of resulting sets is bounded by a power of $|\log h|$. Take one of largest mass and pass to a subsequence on which the ratios converge uniformly on the chosen sets to limits $v_f\ge0$. Put $r_i=\max_{f\in\BB_i}(a_f-v_f)\ge0$, using the constant $1$. By \eqref{scaled},
$$Q_{i,h}=h^{-2r_i+o(1)},\qquad \rho_h=h^{2\sum_i c_i r_i+o(1)}.$$
The discarded mass is negligible since $h^{2A_*+1}/h^{2A_*+1/k}\to0$. The mass of the chosen set is therefore at least $h^{2A_*+o(1)}$. Hence its volume is at least $h^{2A+o(1)}$ with $A=A_*-\sum_i c_i r_i$. In particular $A\ge0$ since $E$ is compact.

The coordinates have order zero on $E$. Clearing negative powers and adjoining the coordinates as in Lemma~\ref{finite}, we obtain by Theorem~\ref{orders} a test of cost at most $A$ realizing all the $v_f$. Put $S_i(v)=\sum_{f\in\BB_i} e^{-J_i v_f}$. By minimality of $F_*$ and \eqref{layers},
\begin{equation}\label{masscost}
\sum_i c_i r_i=A_*-A\le\sum_i\frac{c_i}{J_i}\log\frac{S_i(v)}{S_i(a)} .
\end{equation}
Indeed, the bases $\BB_i$ are adapted to $F_*$, while for the new test their sums are upper bounds for the minima in \eqref{layers}.

Since $a_f\le v_f+r_i$ for $f\in\BB_i$, we have
$$S_i(a)\ge e^{-J_ir_i}S_i(v).$$
If $r_i>0$, the term for $1$ makes the inequality strict. Thus the right hand side of \eqref{masscost} is at most $\sum_i c_i r_i$, with equality only if every $r_i=0$. It follows that $v_f\ge a_f>0$ for all basis elements other than $1$. In each group these elements span the functions vanishing at $\zeta$, including $z_j-\zeta_j$ for $1\le j\le n$. Hence all $z_j-\zeta_j$ tend uniformly to zero on the chosen sets, contradicting their containment in $E$.
\end{proof}

\subsection{A weighted inequality for hollow convex bodies}
Let $h_K(x)=\max_{\mathbf p\in K}\langle\mathbf p,x\rangle$ be the support function of a convex body $K$. For any weight $w\ge c e^{-2h_K}$ with $c>0$, a square-integrable monomial $z^{\mathbf m}$ must have $\mathbf m\in\interior K$. For hollow $K$ this excludes all such monomials. The proof uses this observation for each Fourier coefficient in the angular variables.

For a smooth real function $\phi$ on $X$ put
$$H_\phi[v]=D_v^2\phi+D_{\mathcal J v}^2\phi,\qquad
  \mathcal J(s,t)=(-t,s),\qquad v=(s,t)\in\R^{2n}.$$
The two directions are perpendicular and have the same length.

\begin{lemma}\label{approx}
Let $K$ be a convex body in $\R^n$ hollow with respect to $\Z^n$. Let $\phi$ be smooth and real on $X$, and suppose that $w=e^{-\phi}$ satisfies
\begin{equation}\label{support}
 w(x,\theta)\ge c e^{-2h_K(x)}\quad\text{on }X
\end{equation}
for some $c>0$. Suppose also that $H_\phi[v]\ge0$ on $X$ and $H_\phi[v]\ge\kappa |v|^2$ on a compact set $E$ for all $v\in\R^{2n}$, where $\kappa>0$. Then every smooth real function $\chi$ of compact support with $\nabla\chi=0$ off $E$ satisfies
\begin{equation}\label{approxbound}
 \kappa\int_X|\chi|^2 w\,dV\le\int_E|\nabla\chi|^2w\,dV .
\end{equation}
\end{lemma}

\begin{proof}
An angular frequency $\mathbf m\in\Z^n$ occurs in the monomial
$z^{\mathbf m}=e^{\langle\mathbf m,x\rangle}e^{i\langle\mathbf m,\theta\rangle}$.
To compare the growth of a Fourier coefficient with that of this monomial we use
$$\mathcal P_j=\partial_{x_j}+i\partial_{\theta_j},\qquad
  \mathcal P u=(\mathcal P_1 u,\ldots,\mathcal P_n u).$$
Indeed,
$$\mathcal P_j\big(a(x)e^{i\langle\mathbf m,\theta\rangle}\big)
       =(\partial_{x_j}a-m_j a)e^{i\langle\mathbf m,\theta\rangle}.$$
Thus $\mathcal P z^{\mathbf m}=0$. For real $\chi$ we have $|\mathcal P\chi|^2=|\nabla\chi|^2$.

In $L^2(w\,dV)$ write
$$\langle u,v\rangle_w=\int_X u\overline v\,w\,dV,\qquad
  \|u\|_w^2=\int_X|u|^2 w\,dV,\qquad
  \|\mathcal P u\|_w^2=\sum_j\|\mathcal P_j u\|_w^2.$$
For vectors we sum the inner products of the components. We omit the subscript $w$ below.

We use the integration by parts identity underlying H\"ormander's estimate \cite{Ho}. On the line, integration by parts with weight $e^{-\phi}$ moves $D$ to the other factor as $D^*=-D+\phi'$. Interchanging the two derivatives gives $DD^*u-D^*Du=\phi''u$. In our coordinates, writing $\overline{\mathcal P}_j=\partial_{x_j}-i\partial_{\theta_j}$, we have
$$\mathcal P_j^*v=-\overline{\mathcal P}_j v+(\overline{\mathcal P}_j\phi)v,\qquad
 \mathcal P_k\mathcal P_j^*v-\mathcal P_j^*\mathcal P_k v
                  =(\mathcal P_k\overline{\mathcal P}_j\phi)v.$$
For smooth complex-valued $u$ of compact support put
$$\mathcal A u=\sum_j\mathcal P_j^*\mathcal P_j u
       =-\Delta u+\sum_j b_j\mathcal P_j u,\qquad b_j=\overline{\mathcal P}_j\phi,$$
where $\Delta$ is the sum of the second partial derivatives in all $2n$ coordinates. Thus $\langle\chi,\mathcal A u\rangle=\langle\mathcal P\chi,\mathcal P u\rangle$. We shall bound the integral of $|\mathcal P u|^2 w$ on $E$ in terms of $\|\mathcal A u\|^2$.

Moving one derivative at a time and using $\mathcal P_k\mathcal P_j=\mathcal P_j\mathcal P_k$, we obtain
\begin{equation}\label{squares}
\begin{aligned}
 \|\mathcal A u\|^2
 &=\sum_{j,k}\langle\mathcal P_k\mathcal P_j^*\mathcal P_j u,\mathcal P_k u\rangle\\
 &=\sum_{j,k}\|\mathcal P_j\mathcal P_k u\|^2
  +\int_X\sum_{j,k}(\mathcal P_k\overline{\mathcal P}_j\phi)
               (\mathcal P_j u)\overline{\mathcal P_k u}\,w\,dV .
\end{aligned}
\end{equation}
At a fixed point write $\mathcal P u=s+it$ and $v=(s,t)$. The quadratic form in the integral equals $H_\phi[v]$. Indeed, keeping $s,t$ fixed, we have
$$\sum_j(s_j+it_j)\overline{\mathcal P}_j=D_v-iD_{\mathcal J v},\qquad
 (D_v+iD_{\mathcal J v})(D_v-iD_{\mathcal J v})\phi=H_\phi[v].$$
It follows from \eqref{squares} that
$$\kappa\int_E|\mathcal P u|^2 w\,dV\le\|\mathcal A u\|^2.$$
Since $\mathcal P\chi$ vanishes off $E$, Cauchy's inequality now gives
\begin{equation}\label{dual}
 |\langle\chi,\mathcal A u\rangle|^2
   =|\langle\mathcal P\chi,\mathcal P u\rangle|^2
   \le\frac1\kappa\int_E|\nabla\chi|^2w\,dV\,\|\mathcal A u\|^2 .
\end{equation}

It suffices to prove that the functions $\mathcal A u$, for smooth $u$ of compact support, are dense in $L^2(w\,dV)$. Indeed, we can then let $\mathcal A u$ tend to $\chi$ in \eqref{dual} to get \eqref{approxbound}. Suppose that $g\in L^2(w\,dV)$ satisfies $\langle\mathcal A u,g\rangle=0$ for all such $u$. We show that $g=0$.

If $g$ were smooth and compactly supported, we could take $u=g$ in $\langle\mathcal A u,g\rangle=0$ and obtain $\mathcal P g=0$. We use local averages and a cutoff to approximate $g$ by smooth functions whose $\mathcal P$ derivatives tend to zero on compact sets. For $0<a<1$ let $M_a f(y)$ be the average of $f(y+s)$ against a smooth even probability density supported on $|s|\le a$, with the angles taken modulo $2\pi$. Put
$$v_a=w^{-1}M_a(wg).$$
These functions are smooth and tend to $g$ in $L^2$ on compact sets. Indeed, $w$ and $w^{-1}$ are locally bounded, and convergence of the averages follows first for continuous functions and then by $L^2$ approximation.

For $u$ supported on $|x|\le 2R$, all pairings with $v_a$ and $\mathcal P v_a$ below are integrals over compact sets. By integration by parts, evenness of the density and $\langle\mathcal A M_a u,g\rangle=0$,
$$\langle\mathcal P u,\mathcal P v_a\rangle
 =\langle\mathcal A u,v_a\rangle
 =\langle(M_a\mathcal A-\mathcal A M_a)u,g\rangle.$$
The Laplacian commutes with averaging. The difference on the right is therefore the average of
$$\sum_j\big(b_j(y+s)-b_j(y)\big)\mathcal P_j u(y+s).$$
On $|x|\le 2R+2$ the coefficient differences are $O_R(a)$ and the ratios $w(y+s)/w(y)$ are bounded above and away from zero. Thus
\begin{equation}\label{local}
 |\langle\mathcal P u,\mathcal P v_a\rangle|
 \le C_R a\|\mathcal P u\|\,\|g\|.
\end{equation}

Take a smooth cutoff $0\le\eta_R\le1$ equal to one for $|x|\le R$ and zero for $|x|\ge2R$, with $|\nabla\eta_R|\le C/R$ for an absolute constant $C$. Put $u=\eta_R^2 v_a$ in \eqref{local}. Writing $X_a=\|\eta_R\mathcal P v_a\|$ and $Y_a=\|v_a\mathcal P\eta_R\|$, the product rule gives
$$X_a^2\le 2X_aY_a+C_R a\|g\|(X_a+2Y_a).$$
For fixed $R$, $Y_a$ tends to $\|g\mathcal P\eta_R\|\le C\|g\|/R$. The quadratic bound thus gives, for every $r<R$,
$$\limsup_{a\downarrow0}\left(\int_{|x|\le r}|\mathcal P v_a|^2 w\,dV\right)^{1/2}
 \le 2C\|g\|/R.$$
Letting $R$ tend to infinity shows that $\mathcal P v_a$ tends to zero in ordinary $L^2$ on every compact set.

Fix $\mathbf m\in\Z^n$ and denote the Fourier coefficient in the angles by a hat. Set
$$F_a(x)=e^{-\langle\mathbf m,x\rangle}\widehat v_a(x,\mathbf m),\qquad
 F(x)=e^{-\langle\mathbf m,x\rangle}\widehat g(x,\mathbf m).$$
On every bounded ball we have $F_a\to F$ and
$$\nabla F_a=e^{-\langle\mathbf m,x\rangle}\widehat{\mathcal P v_a}(x,\mathbf m)\longrightarrow0$$
in $L^2$. Hence $F$ is constant almost everywhere. Indeed, on the ball $B_r$ of radius $r$ about the origin, integration along line segments gives, for any fixed $t\in\R^n$,
$$\|F_a(\cdot+t)-F_a\|_{L^2(B_r)}
 \le |t|\,\|\nabla F_a\|_{L^2(B_{r+|t|})}\longrightarrow0.$$
Thus $F(x+t)=F(x)$ for almost every $x$ for each $t$. By Fubini's theorem $F(x')=F(x)$ for almost every pair $(x,x')$.

It follows that $\widehat g(x,\mathbf m)=c_{\mathbf m}e^{\langle\mathbf m,x\rangle}$. If $c_{\mathbf m}\ne0$, Cauchy's inequality in the angles and \eqref{support} give
$$\int_{\R^n}e^{2(\langle\mathbf m,x\rangle-h_K(x))}\,dx<\infty.$$
Since $K$ is hollow, $\mathbf m\notin\interior K$. Choose a unit vector $e$ with $\langle\mathbf m,e\rangle\ge h_K(e)$. On the half-cylinder $x=te+\xi$, $t\ge0$, $\xi\perp e$, $|\xi|\le1$, we have $\langle\mathbf m,x\rangle-h_K(x)\ge\langle\mathbf m,\xi\rangle-h_K(\xi)$. This gives a uniform positive lower bound for the integrand on a set of infinite volume, a contradiction. Thus every angular Fourier coefficient of $g$ vanishes almost everywhere. By Fourier uniqueness $g=0$, proving the density assertion.
\end{proof}

\subsection{A hollow translate at the covering radius}

\begin{proof}[Proof of Theorem~\ref{translate}]
Suppose $s=\mu(Q,\Z^n)>L_n(R)$. Choose $L_n(R)<b<s$ and take the corresponding list and test $F_*$ as above. By Section~\ref{sumsets} some translate $K=sQ+\mathbf u$ is hollow. To obtain a constant $\kappa$ in Lemma~\ref{approx} independent of $h$, put $\tau=s-b>0$ and set
\begin{equation}\label{weighted}
 w_h=e^{-\phi_h}=e^{-2\langle\mathbf u,x\rangle}H^{-\tau}\rho_h,\qquad H(x)=1+\sum_{j=1}^n e^{2x_j}.
\end{equation}
Fix $U_0,U,E$ as in Lemma~\ref{mass}. On $\overline U$ the factor multiplying $\rho_h$ is bounded above and away from zero independently of $h$. Thus \eqref{innerouter} holds for $w_h$ with possibly different $c,C$.

Every exponent of a basis element in $\BB_i$ belongs to $A_{J_i}\subseteq J_iQ$. Since $\mathbf 0,\mathbf e_1,\ldots,\mathbf e_n\in Q$, we have
$$Q_{i,h}\le C_{i,h}e^{2J_i h_Q(x)},\qquad H(x)\le(n+1)e^{2h_Q(x)}.$$
Thus $w_h\ge c_h e^{-2h_K(x)}$ with $c_h>0$, since $h_K(x)=\langle\mathbf u,x\rangle+s h_Q(x)$ and $\tau+\sum_i c_iJ_i=s$. The constant $c_h$ in \eqref{support} may depend on $h$.

For $F=(h^{-a_f}f)_{f\in\BB_i}$ we have $Q_{i,h}=|F|^2$ and $D_{\mathcal J v}F=iD_vF$ term by term. Hence $D_{\mathcal J v}^2 F=-D_v^2 F$. Putting $B=|F|^2$, we obtain
$$H_B[v]=4|D_v F|^2,\qquad
 (D_v B)^2+(D_{\mathcal J v}B)^2=4|\langle D_v F,F\rangle|^2.$$
The chain rule and Cauchy's inequality now give
$$H_{\log B}[v]
    =4\,\frac{|F|^2|D_vF|^2-|\langle D_vF,F\rangle|^2}{|F|^4}\ge0.$$

For $F=(1,z_1,\ldots,z_n)$ we have $|F|^2=H$. If $v=(\xi,\eta)\ne0$, then
$$D_v F=\big(0,(\xi_1+i\eta_1)z_1,\ldots,(\xi_n+i\eta_n)z_n\big)$$
is nonzero and cannot be proportional to $F$. Hence $H_{\log H}[v]>0$ by strictness in Cauchy's inequality. The translation term in $\phi_h$ is linear. Thus $H_{\phi_h}[v]\ge\tau H_{\log H}[v]\ge0$ on $X$, and on $E$ we have $H_{\phi_h}[v]\ge\kappa|v|^2$ with
$$\kappa=\tau\min_{y\in E,\ |v|=1}H_{\log H}(y)[v]>0$$
by compactness. This constant is independent of $h$.

Take a smooth real function $\chi$ equal to one on $U_0$ and supported in $U$. Lemma~\ref{approx} gives
$$\kappa\int_X\chi^2w_h\,dV\le\int_E|\nabla\chi|^2w_h\,dV.$$
By \eqref{innerouter}, dividing by $h^{2A_*}$ gives $c\kappa\le C\|\nabla\chi\|_\infty^2 h^\delta$. This is impossible for sufficiently small $h$, proving Theorem~\ref{translate}.
\end{proof}

\section{The two flatness bounds and covering minima}\label{consequences}

We now deduce Theorem~\ref{two} from Theorem~\ref{main}. Applying the same argument to projections gives estimates for all the covering minima.

We first justify the extrema over projections in Sections~\ref{intro} and~\ref{sumsets}. Since $K$ contains a ball of positive radius, $\vol_d(\pi_d K)$ is bounded away from zero uniformly in $\pi_d$. Hence an upper bound on $\vol_d(\pi_d K)/\det(\pi_d\Lambda)$ gives an upper bound on $1/\det(\pi_d\Lambda)$. This is the determinant of the dual lattice $(\pi_d\Lambda)^*$, which is a rank-$d$ sublattice of $\Lambda^*$. The exterior product of a basis of $(\pi_d\Lambda)^*$ belongs to $\bigwedge^d\Lambda^*$ and has norm $1/\det(\pi_d\Lambda)$. Only finitely many such products satisfy the bound, and each determines the projection space.
\subsection{Direct sums}
Translate $K$ so that $\mathbf 0\in\interior K$. For an integer $m\ge1$ put
$$K^{\oplus m}=\{(x_1,\ldots,x_m)\in(\R^n)^m:\textstyle\sum_{i=1}^m p_K(x_i)\le1\},$$
where $p_K$ is the gauge of $K$ as in Section~\ref{sumsets}. Write
$$t_0=1,\qquad t_d=\frac{R_d(K,\Lambda)^d}{d!}\quad(1\le d\le n).$$

\begin{lemma}\label{directsum}
We have $\mu(K^{\oplus m},\Lambda^m)=m\mu(K,\Lambda)$ and, for $1\le D\le mn$,
\begin{equation}\label{sumvol}
 \frac{R_D(K^{\oplus m},\Lambda^m)^D}{D!}
 \le\max_{\substack{d_1+\cdots+d_m=D\\0\le d_i\le n}}\prod_{i=1}^m t_{d_i}.
\end{equation}
\end{lemma}

\begin{proof}
Minimizing $\sum_i p_K(x_i-z_i)$ over $(z_1,\ldots,z_m)\in\Lambda^m$ gives $\sum_i d_{K,\Lambda}(x_i)$. Taking the maximum over the $x_i$ proves the first assertion.

Fix a projection $\pi_D$ for which $\Gamma=\pi_D\Lambda^m$ is a lattice. Let $\iota_i$ be the inclusion of $\R^n$ into the $i$th summand and put $S_i=\pi_D\iota_i$. By the definition of the gauge, $K^{\oplus m}$ is the convex hull of the $\iota_i K$. Thus
$$F=\pi_D K^{\oplus m}=\conv\bigcup_{i=1}^m S_iK.$$
The spaces $S_i\R^n$ may overlap. Put $U_0=\{\mathbf 0\}$ and
$$U_i=U_{i-1}+S_i\R^n,\qquad E_i=U_i\cap U_{i-1}^{\perp}.$$
Let $T_i$ be $S_i$ followed by orthogonal projection onto $E_i$. Then $T_i\R^n=E_i$. Put $d_i=\dim E_i$, so $\sum_i d_i=D$. We omit indices with $d_i=0$ in the products and constructions below.

Since $U_{i-1}$ is spanned by vectors of $\Gamma$, the projection of $\Gamma$ onto $U_{i-1}^{\perp}$ is a lattice in its span. Hence its subgroup $T_i\Lambda$ is a lattice in $E_i$. Lift a basis of $T_i\Lambda$ to vectors of $S_i\Lambda$. In the orthogonal decomposition $U_m=E_1\oplus\cdots\oplus E_m$ the matrix of all these lifts is block triangular, with the chosen bases on the diagonal. The lifts generate a sublattice of $\Gamma$ of full rank. Thus
$$\det\Gamma\le\prod_i\det(T_i\Lambda).$$

We use the same determinant calculation to show that
\begin{equation}\label{blockvol}
 D!\vol_D(F)\ge\prod_i d_i!\vol_{d_i}(T_iK).
\end{equation}
For $0<\eps<1$ choose polytopes $(1-\eps)T_iK\subseteq P_i\subseteq T_iK$. Indeed, $(1-\eps)T_iK$ is a compact subset of the interior of $T_iK$ in $E_i$. Cover it by the interiors of finitely many simplices in $T_iK$ and take the convex hull of their vertices. Triangulate the boundary of $P_i$ and join each $(d_i-1)$-simplex to $\mathbf 0$. For each vertex of the boundary triangulation fix a lift in $S_iK$.

Choose one of the resulting simplices $\Delta_i$ in each $P_i$. The convex hull $\Delta$ of $\mathbf 0$ and the lifts of all their nonzero vertices lies in $F$. By the block triangular form of the matrix of these vertices,
$$D!\vol_D(\Delta)=\prod_i d_i!\vol_{d_i}(\Delta_i).$$
In particular, $\Delta$ is a $D$-dimensional simplex.

An interior point of $\Delta$ determines all the $\Delta_i$. Indeed, write it as a positive linear combination of the lifted vertices with sum of coefficients less than one. Recover the summands in decreasing order of $i$. After subtracting the contributions already recovered, project the remainder onto $E_i$. All earlier summands project to zero. The image lies in the interior of $\Delta_i$ since the coefficients in this summand are positive and sum to less than one. This determines $\Delta_i$ and the coefficients of its nonzero vertices. As their lifts were fixed, we can subtract the corresponding contribution and continue.

Thus the simplices $\Delta$ have disjoint interiors. Summing over all choices gives
$$D!\vol_D(F)\ge\prod_i d_i!\vol_{d_i}(P_i)\ge(1-\eps)^D\prod_i d_i!\vol_{d_i}(T_iK).$$
Since $\eps$ is arbitrary, this proves \eqref{blockvol}. Combining it with the bound on $\det\Gamma$ and factoring each $T_i$ through an orthogonal projection as in Section~\ref{sumsets}, we obtain
$$\frac{\det\Gamma}{D!\vol_D(F)}
 \le\prod_i\frac{\det(T_i\Lambda)}{d_i!\vol_{d_i}(T_iK)}
 \le\prod_i t_{d_i}.$$
Taking the maximum over $\pi_D$ proves \eqref{sumvol}.
\end{proof}

The first term in \eqref{radius} occurs again in the sum for $d=1$. Applying Theorem~\ref{main} to $K^{\oplus m}$ reduces its contribution as follows.

\begin{corollary}\label{refined}
Let $a_d\ge R_d/(d!)^{1/d}$ for $1\le d\le n$. If $b_0=1$ and $b_d=a_d^d$ form a log-concave sequence, that is, $b_d^2\ge b_{d-1}b_{d+1}$ for $1\le d<n$, then
\begin{equation}\label{average}
 \mu(K,\Lambda)\le\sum_{d=1}^n a_d+\frac{a_1-a_n}{2}.
\end{equation}
In particular, taking all $a_d$ equal to $g_1(R(K,\Lambda))$ gives
\begin{equation}\label{constant}
 \mu(K,\Lambda)\le n\max_{1\le d\le n}\frac{R_d}{(d!)^{1/d}}.
\end{equation}
\end{corollary}

\begin{proof}
Put $a_0=a_1$. The ratios $b_d/b_{d-1}$ are nonincreasing, so their geometric means $a_d$ over the first $d$ terms are also nonincreasing. For $1\le D\le mn$ write
$$D=mq+r,\qquad 0\le q<n,\qquad 1\le r\le m.$$
If $s+2\le t$, then $b_s b_t\le b_{s+1}b_{t-1}$. Hence for $\sum_i d_i=D$ the product $\prod_i b_{d_i}$ is largest when $m-r$ indices equal $q$ and $r$ equal $q+1$. Since $t_d\le b_d$, Lemma~\ref{directsum} gives
$$\frac{R_D(K^{\oplus m},\Lambda^m)}{(D!)^{1/D}}
 \le a_q^{q(m-r)/D}a_{q+1}^{(q+1)r/D}
 \le\left(1-\frac rm\right)a_q+\frac rm a_{q+1}=:u_D.$$
The last inequality follows by the weighted arithmetic-geometric mean inequality, since $(q+1)r/D\ge r/m$ and $a_{q+1}\le a_q$.

As $u_D$ is nonincreasing in $D$, it also bounds $g_D(R(K^{\oplus m},\Lambda^m))$ in \eqref{envelope}. Applying Theorem~\ref{main} and summing first over $r$ we obtain
\begin{align*}
 m\mu(K,\Lambda)&\le u_1+\sum_{D=1}^{mn}u_D\\
 &=a_1+\sum_{q=0}^{n-1}\left(\frac{m-1}{2}a_q+\frac{m+1}{2}a_{q+1}\right)\\
 &=m\left(\sum_{d=1}^n a_d+\frac{a_1-a_n}{2}\right)+\frac{a_1+a_n}{2}.
\end{align*}
Since $m$ is arbitrary, this proves \eqref{average}.
\end{proof}

\subsection{The two flatness constants}
The images of the projections $\pi_1$ are precisely the lines spanned by primitive vectors $\mathbf u\in\Lambda^*$. In the unit direction $\mathbf u/\|\mathbf u\|$, the lattice spacing is $1/\|\mathbf u\|$, since $\langle\mathbf u,\Lambda\rangle=\Z$. The length of the projected interval is $\max_{x,y\in K}\langle\mathbf u,x-y\rangle/\|\mathbf u\|$. Dividing the spacing by this length and taking the maximum over the primitive vectors gives $R_1=1/\ww(K,\Lambda)$.

The two flatness constants can now be written as
\begin{equation}\label{ratios}
 \operatorname{Flt}(n)=\sup_{K,\Lambda}\frac{\mu(K,\Lambda)}{R_1(K,\Lambda)},
 \qquad
 C_{\mathrm{KL}}(n)=\sup_{K,\Lambda}\frac{\mu(K,\Lambda)}{\mu_{\mathrm{KL}}(K,\Lambda)}.
\end{equation}
Indeed, both suprema are over all pairs $(K,\Lambda)$, and $\mu(K,\Lambda)\ge1$ for hollow $K$. Conversely, by Section~\ref{sumsets} some translate of $\mu(K,\Lambda)K$ is hollow. Evaluating $1/R_1$ and $1/\mu_{\mathrm{KL}}$ on this translate gives the two ratios by homogeneity.

For the flatness constant we need to compare the least projected volume in dimension $d$ with the lattice width. Fix $\pi_d$ and write $P=\pi_d K$ and $\Gamma=\pi_d\Lambda$. Since $\Gamma^*=\Lambda^*\cap\pi_d(\R^n)$, each direction $\mathbf u\in\Gamma^*\setminus\{\mathbf 0\}$ gives the same width on $P$ and $K$. Hence $\ww(P,\Gamma)\ge\ww(K,\Lambda)$. By the consequence of Makai's inequality due to Lian and Xue \cite[Corollary~4.1]{LX},
$$\frac{d!\vol_d(P)}{\det\Gamma}\ge\frac{d+1}{2^d}\,\ww(P,\Gamma)^d.$$
For centrally symmetric $P$, translating the center to the origin and applying the symmetric case of the same corollary gives the factor $1$ in place of $(d+1)/2^d$. Taking $d$th roots and the maximum over $\pi_d$ gives
\begin{equation}\label{widthbound}
 \frac{R_d}{(d!)^{1/d}}\le\frac{2R_1}{(d+1)^{1/d}},\qquad
 \frac{R_d}{(d!)^{1/d}}\le R_1\quad\text{if $K$ is centrally symmetric}.
\end{equation}

\begin{proof}[Proof of Theorem~\ref{two}]
Since $(d+1)^{1/d}$ is the geometric mean of the decreasing factors $1+1/j$, $1\le j\le d$, it decreases with $d$. By \eqref{constant} and \eqref{widthbound},
$$\mu(K,\Lambda)\le\frac{2n}{(n+1)^{1/n}}R_1,\qquad
  \mu(K,\Lambda)\le nR_1\quad\text{if $K$ is centrally symmetric}.$$
The width bounds follow since $\mu(K,\Lambda)\ge1$ for hollow $K$ and $R_1=1/\ww(K,\Lambda)$. The lower bound $2n-O(\sqrt n)$ of Mayrhofer, Schade and Weltge \cite{MSW} gives the stated limit.

Let $B_1^n=\conv\{\pm\mathbf e_1,\ldots,\pm\mathbf e_n\}$. Its lattice width with respect to $\Z^n$ is $2$. Rounding each coordinate to a nearest integer gives $\mu(B_1^n,\Z^n)\le n/2$, and the point $(1/2,\ldots,1/2)$ gives equality. Thus $(1/2,\ldots,1/2)+(n/2)B_1^n$ is hollow and has width $n$.

For the subspace flatness constant take $a_d=\mu_{\mathrm{KL}}/(d!)^{1/d}$ in Corollary~\ref{refined}. Indeed, $R_d\le\mu_{\mathrm{KL}}$ and $b_d/b_{d-1}=\mu_{\mathrm{KL}}/d$ is decreasing. Thus \eqref{average} gives $\mu(K,\Lambda)\le C_n\mu_{\mathrm{KL}}(K,\Lambda)$. By \eqref{ratios} and the calculation for $S_n$ in Section~\ref{sharp},
\begin{equation}\label{KLconstant}
 H_n\le C_{\mathrm{KL}}(n)\le\sum_{d=1}^n(d!)^{-1/d}+\frac{1-(n!)^{-1/n}}2.
\end{equation}
By Stirling's formula, $(d!)^{-1/d}=e/d+O(\log(2d)/d^2)$, so $C_n=e\log n+O(1)$.
\end{proof}

Thus the two bounds in \eqref{KLconstant} leave a factor of $e$ in the leading term. For flatness, using only $\mu\le C_n\mu_{\mathrm{KL}}$ and $\mu_{\mathrm{KL}}\le2(n!)^{1/n}R_1$ would give $O(n\log(2n))$.

The linear order of $\operatorname{Flt}(n)$ also follows from \eqref{radius} with a weaker volume product estimate. With $P$ and $\Gamma$ as above, put $B=P-P$ and let $B^\circ=\{y:h_B(y)\le1\}$ be its polar in the projection space. Kuperberg's bound \cite{Kup} and Minkowski's first theorem give
$$\vol_d(B)\vol_d(B^\circ)\ge\frac{\pi^d}{d!},\qquad
  \ww(P,\Gamma)^d\vol_d(B^\circ)\le\frac{2^d}{\det\Gamma},$$
since $\ww(P,\Gamma)=\min_{\mathbf 0\ne y\in\Gamma^*}h_B(y)$. For $x\in B/2$ write $x=(p-q)/2$ with $p,q\in P$. Then $P\cap(P+x)$ contains $(P+p)/2$. Hence by Fubini's theorem,
$$4^{-d}\vol_d(B)\vol_d(P)\le\int_{\pi_d(\R^n)}\vol_d(P\cap(P+x))\,dx=\vol_d(P)^2.$$
Thus $R_d/(d!)^{1/d}\le(8/\pi)R_1$ for every $d$, and \eqref{radius} gives $\operatorname{Flt}(n)\le 8(n+1)/\pi$.

\begin{remark}
Following the dimension reduction of Reis and Rothvoss \cite[Corollary~56]{RR}, Letwin, Reis and Rothvoss \cite[Section~4.2]{LRR} construct a strongly log-concave probability measure with uniform image on the torus $\R^n/\Lambda$. Their estimate gives orthogonal projections $\pi_{d_j}^{(j)}$, $0\le j<m$, onto subspaces of dimensions $d_j$ satisfying
$$\mu(K,\Lambda)\le C\sqrt{\log(2n)}\sum_{j=0}^{m-1}R(\pi_{d_j}^{(j)}),\qquad d_j\le n/2^j,$$
where $C$ is absolute. The dependence on the individual dimensions in Theorem~\ref{main} allows us to remove the factor $\sqrt{\log(2n)}$ in both \eqref{oldflat} and \eqref{oldkl}.
\end{remark}

\subsection{Bounds for the covering minima}\label{covermins}
For $1\le i\le n$, let $L$ range over the $(n-i)$-dimensional lattice subspaces of $\R^n$. We define the $i$th covering minimum by
$$\mu_i(K,\Lambda)=\min\{t\ge0:tK+\Lambda+L=\R^n\text{ for every such }L\}.$$
Thus $tK+\Lambda$ must meet every affine $(n-i)$-plane $x+L$ parallel to a lattice subspace, with $x\in\R^n$ arbitrary. In particular, $\mu_n(K,\Lambda)=\mu(K,\Lambda)$.

Kannan and Lov\'asz \cite[Definition (2.1)]{KL} took the infimum over scales for which $tK+\Lambda$ meets all affine $(n-i)$-planes. Both definitions give the value in their projection formula
\begin{equation}\label{minima}
 \mu_i(K,\Lambda)=\max_{\pi_i}\mu(\pi_i K,\pi_i\Lambda).
\end{equation}
Indeed, translate $K$ so that $\mathbf 0\in\interior K$ and put $f=d_{K,\Lambda}$ as in Section~\ref{sumsets}. Let $H$ range over all $(n-i)$-dimensional linear subspaces and put
$$s=\max_{x,H}\inf_{h\in H} f(x+h).$$
Identify $H$ with the orthogonal projection $P_H$ onto $H$. The inner infimum is upper semicontinuous in $(x,H)$, being the infimum over $y\in\R^n$ of the continuous functions $f(x+P_H y)$. The maximum exists by periodicity in $x$ and compactness of the set of these projections. Every $x+H$ is met for $t>s$ and some $x+H$ is missed for $t<s$. Thus $s$ is the original infimum.

Fix a maximizing pair $(x,H)$. Choose a subspace $V\supseteq H$ of largest dimension with $f\ge s$ on $x+V$. If $V$ is not a lattice subspace, the projection of $\Lambda$ onto $V^\perp$ contains nonzero vectors $v_j\to0$. Pass to a subsequence with $v_j/\|v_j\|\to v\in V^\perp$. By periodicity, $f\ge s$ on $x+V+\Z v_j$ since $v_j\in V+\Lambda$. Integer multiples of $v_j$ approximate every point of $\R v$. Continuity gives $f\ge s$ on $x+V+\R v$, contradicting maximality.

Choose an $(n-i)$-dimensional lattice subspace $L_0\subseteq V$. Then $x+L_0$ is missed for every $t<s$. For any $L=\ker\pi_i$ and $z\in\R^n$,
$$(z+L)\cap(tK+\Lambda)\ne\varnothing
 \quad\Longleftrightarrow\quad \pi_i z\in t\pi_i K+\pi_i\Lambda.$$
Hence $\mu(\pi_i K,\pi_i\Lambda)\le s$ for every $\pi_i$, with equality for $\ker\pi_i=L_0$. Thus each projection covers at $s$, so $sK+\Lambda$ meets every $z+L$, proving \eqref{minima}.

The covering radius of an interval is the lattice spacing divided by its length. Thus \eqref{minima} gives $\mu_1=R_1=1/\ww(K,\Lambda)$.

Restricting the Kannan--Lov\'asz bound to ranks at most $i$ gives
$$\mu_{\mathrm{KL},i}(K,\Lambda)=\max_{1\le d\le i}R_d(K,\Lambda).$$
In $L_i(R_1,\ldots,R_i)$ the maxima in \eqref{envelope} also stop at $i$.

\begin{corollary}\label{allmin}
For $1\le i\le n$,
$$\mu_{\mathrm{KL},i}(K,\Lambda)\le\mu_i(K,\Lambda)\le L_i(R_1,\ldots,R_i).$$
Moreover,
$$\mu_i\le\frac{2i}{(i+1)^{1/i}}\mu_1,\qquad \mu_i\le C_i\mu_{\mathrm{KL},i}.$$
If $K$ is centrally symmetric, then $\mu_i\le i\mu_1$, with equality for $(B_1^n,\Z^n)$ for every $i$.
\end{corollary}

\begin{proof}
If $E_d\subset E_i$ are subspaces of dimensions $d$ and $i$, projection first onto $E_i$ and then onto $E_d$ gives the orthogonal projection onto $E_d$. In particular, projecting the lattice $\pi_i\Lambda$ in $E_i$ onto $E_d$ gives $\pi_d\Lambda$. Conversely, for a given $\pi_d$ and $d\le i$ we can choose an $(n-i)$-dimensional lattice subspace of $\ker\pi_d$ and take its orthogonal complement for $E_i$. Then $\pi_i\Lambda$ is a lattice and $E_i$ contains the image of $\pi_d$. Hence
$$\max_{\pi_i} R_d(\pi_i K,\pi_i\Lambda)=R_d(K,\Lambda)\qquad(1\le d\le i).$$
For each $\pi_i$, the volume bound and Theorem~\ref{main} in dimension $i$ give
$$\max_{1\le d\le i}R_d(\pi_i K,\pi_i\Lambda)\le\mu(\pi_i K,\pi_i\Lambda)\le L_i(R_1,\ldots,R_i).$$
Here we used $R_d(\pi_i K,\pi_i\Lambda)\le R_d(K,\Lambda)$ and the monotonicity of $L_i$ in each argument. Taking the maximum and using \eqref{minima} proves the first assertion.

For each $\pi_i$ we also have $R_1(\pi_i K,\pi_i\Lambda)\le\mu_1$ and $\mu_{\mathrm{KL}}(\pi_i K,\pi_i\Lambda)\le\mu_{\mathrm{KL},i}$. The estimates in the proof of Theorem~\ref{two} in dimension $i$ give the remaining bounds, since projection preserves central symmetry. For $B_1^n$ and $\Z^n$ we have $\mu_1=1/2$. Projection onto the first $i$ coordinates gives $\mu_i\ge\mu(B_1^i,\Z^i)=i/2$, as required.
\end{proof}

\subsection{Sharpness for coordinate simplices}\label{sharp}
We recall the calculation of Kannan and Lov\'asz \cite{KL}. Let $S=\conv(\mathbf 0,a_1\mathbf e_1,\ldots,a_n\mathbf e_n)$ with $0<a_1\le\cdots\le a_n$. Then
$$\mu(S,\Z^n)=\sum_{j=1}^n\frac1{a_j},\qquad
 R_d(S,\Z^n)=\left(\frac{d!}{a_1\cdots a_d}\right)^{1/d}.$$
Put $s=\sum_j 1/a_j$. Rounding down each coordinate leaves a vector in $[0,1)^n\subset sS$, so $sS+\Z^n=\R^n$. Every lattice point $x$ with positive coordinates satisfies $\sum_j x_j/a_j\ge s$. Thus $sS$ is hollow, proving the first equality.

To compute $R_d(S,\Z^n)$, fix $\pi_d$ and choose independent vectors $\pi_d\mathbf e_{j_1},\ldots,\pi_d\mathbf e_{j_d}$ with $j_1<\cdots<j_d$. The simplex on $\mathbf 0$ and the points $a_{j_k}\pi_d\mathbf e_{j_k}$ has volume in units of $\det(\pi_d\Z^n)$ at least $a_1\cdots a_d/d!$, since the independent vectors generate a sublattice of index at least one. Projection onto the first $d$ coordinates gives equality.

The same choice of independent vectors gives
$$\mu_i(S,\Z^n)=\sum_{k=1}^i\frac1{a_k}.$$
Indeed, use the independent vectors $\pi_i\mathbf e_{j_k}$ as coordinates in the image of $\pi_i$. Rounding down in these coordinates shows that the simplex on $\mathbf 0$ and $a_{j_k}\pi_i\mathbf e_{j_k}$ covers with the lattice generated by the $\pi_i\mathbf e_{j_k}$ at scale $\sum_k1/a_{j_k}$. This scale is at most the displayed sum, and both the simplex and the lattice are contained in the respective images. Projection onto the first $i$ coordinates gives equality in \eqref{minima}.

For $a_j=j$ we obtain the simplex $S_n$ of the introduction. In this case $R_d=1$ for every $d$ and $\mu_i=H_i$. In particular,
$$\frac{\mu(S_n,\Z^n)}{\mu_{\mathrm{KL}}(S_n,\Z^n)}=H_n,$$
which proves the lower bound in \eqref{KLconstant} by \eqref{ratios}. More generally, $\mu_i/\mu_{\mathrm{KL},i}=H_i$.

For $a_j=1$ we have $R_d=(d!)^{1/d}$ and $\mu_i=i$. Hence $\mu_i/\mu_1=i$. These two examples show that both orders in Corollary~\ref{allmin} are best possible. In the second example the right hand side of \eqref{radius} is $n+1$, whereas \eqref{constant} gives the exact value $\mu=n$.

\begin{remark}\label{threshold}
The difference between $n$ and $n+1$ in the last example already occurs in Proposition~\ref{point}. We show that the condition $b>L_n(R)$ there is sharp, where $b=\sum_i c_iJ_i$. Let $a>n$ be an integer and put
$$P=a\conv(\mathbf 0,\mathbf e_1,\ldots,\mathbf e_n)-(\mathbf e_1+\cdots+\mathbf e_n).$$
Take $Q=P$ in Theorem~\ref{translate}. Since $a\ge n+1$, we have $\mathbf 0\in\interior P$ and $\mathbf e_j\in P$ for every $j$. Before translation each lattice point in the $j$th dilate is a sum of at most $ja$ standard unit vectors. Partition them into $j$ groups of size at most $a$, allowing empty groups. Translating back gives $A_j=jP\cap\Z^n$. By the preceding calculation,
$$\mu(P,\Z^n)=\frac na,\qquad L_n(R)=\frac{n+1}{a}.$$
We claim that for $ab\le n+1$ the identity test on a polydisc in $X$ minimizes \eqref{objective}. Its center has dimension $n$.

Removing a common monomial of order zero from $V_J$ gives all polynomials of degree at most $aJ$. Put $N_k=\binom{n+k}{n}$ for $k\ge0$. For any basis $f_1,\ldots,f_N$ of the polynomials of degree at most $k$, with $N=N_k$, we have
\begin{equation}\label{detbound}
 \sum_{l=1}^N v(f_l)\le \frac{kN}{n+1}A(F).
\end{equation}
Let $C_{\alpha l}$ be the coefficient of $w^\alpha$ in $f_l(F_h(y+w))$, $|\alpha|\le k$. Each entry of column $l$ has order at least $v(f_l)$ since differentiation in $y$ cannot lower the order in $h$.

First expand the $f_l$ at $F_h(y)$. The coefficient matrix has constant nonzero determinant since translation acts triangularly on monomials with diagonal entries one. Substitution of $F_h(y+w)-F_h(y)=DF_h(y)w+O(|w|^2)$ through degree $k$ is triangular by degree, with diagonal blocks induced by $w\mapsto DF_h(y)w$ on homogeneous polynomials. Triangularizing $DF_h(y)$ over $\C$, we see that each diagonal entry occurs in the product of the block determinants with exponent
$$\sum_{|\alpha|\le k}\alpha_1=\binom{n+k}{n+1}=\frac{kN}{n+1}.$$
Thus $\det C$ is a nonzero constant times $(\det DF_h(y))^{kN/(n+1)}$. Taking orders gives \eqref{detbound}.

Apply \eqref{detbound} with $k=aJ$ to an adapted basis in degree $J$, after removal of the common monomial. By Jensen's inequality,
$$\log Z_J(v,J)\ge\log N_{aJ}-\frac J{N_{aJ}}\sum_{l=1}^{N_{aJ}}v(f_l)\ge\log N_{aJ}-\frac{aJ^2}{n+1}A(F).$$
For the identity test the cost and all basis orders are zero. Consequently
$$\FF(F)\ge\FF(\mathrm{id})+\left(1-\frac{ab}{n+1}\right)A(F).$$
This proves the claim. Even at $ab=n+1$, equality forces $A(F)=0$. Indeed, equality in Jensen's inequality makes all orders in each basis equal, hence zero since the basis spans $1$. Then $\FF(F)=\FF(\mathrm{id})+A(F)$. Thus every minimizing center has dimension $n$ for $ab\le n+1$, since $\det DF_0$ is nonzero somewhere when $A(F)=0$.
\end{remark}

\end{document}